\documentclass[12pt]{amsart}       
\usepackage{txfonts}
\usepackage{amssymb}
\usepackage{eucal}
\usepackage{graphicx}
\usepackage{amssymb}
\usepackage{amsmath}
\usepackage{amscd}
\usepackage[all]{xy}           
\usepackage{amsfonts,latexsym}
\usepackage{xspace}
\usepackage{epsfig}
\usepackage{float}
\usepackage{mathrsfs} 
\usepackage{color}
\usepackage{fancybox}
\usepackage{colordvi}
\usepackage{multicol}
\usepackage{colordvi}
\usepackage{ifpdf}
\usepackage[colorlinks,final,backref=page,hyperindex]{hyperref}

\makeatletter
\newcommand{\model@english@today}{%
  \ifcase\month\or January\or February\or March\or April\or May\or June%
  \or July\or August\or September\or October\or November\or December\fi
  \space\number\day, \number\year}
\let\today\model@english@today
\AtBeginDocument{%
  \let\today\model@english@today
}
\makeatother

\usepackage{amsmath, amssymb, mathtools}
\usepackage{tikz-cd} 
\usepackage{tikz}

\usepackage{graphicx}

\usepackage{longtable}
\usepackage{booktabs}
\usepackage{array}

\usepackage{xcolor}
\usepackage[most]{tcolorbox}
\usepackage{enumitem}
\newtheorem{theorem}{Theorem}[section]

\newtheorem{proposition}[theorem]{Proposition}
\newtheorem{lemma}[theorem]{Lemma}

\newtheorem{corollary}[theorem]{Corollary}
\newtheorem{prop-def}{Proposition-Definition}[section]
\newtheorem{coro-def}{Corollary-Definition}[section]

\theoremstyle{definition}
\newtheorem{definition}[theorem]{Definition}
\newtheorem{remark}[theorem]{Remark}

\newcommand{\A}{\mathcal A}

\newcommand{\E}{\mathsf E}

\newcommand{\Pp}{\mathbb P}
\newcommand{\R}{\mathbb R}
\newcommand{\C}{\mathbb C}

\newcommand{\Id}{\operatorname{Id}}

\newcommand{\loc}{\mathrm{loc}}

\newcommand{\cQ}{\mathcal Q}
\newcommand{\bcQ}{\mathfrak Q}
\newcommand{\cL}{\mathcal L}
\newcommand{\cJ}{\mathcal J}

\newcommand{\cS}{\mathcal S}
\newcommand{\cU}{\mathcal U}
\newcommand{\bbX}{\mathbb X}
\newcommand{\bbx}{\mathbb X}
\newcommand{\bbB}{\mathbb B}

\newcommand{\dd}{\,d}
\newcommand{\sharpact}{\mathbin{\sharp}}
\newcommand{\norm}[1]{\left\lVert #1\right\rVert}
\newcommand{\abs}[1]{\left|#1\right|}

\newcommand{\e}{\mathrm e}

\newcommand{\nc}{\newcommand}
\nc{\Liu}[1]{\textcolor{red}{#1}}
\nc{\tblue}[1]{\textcolor{blue}{#1}}
\nc{\tgreen}[1]{\textcolor{green}{#1}}
\nc{\tpurple}[1]{\textcolor{purple}{#1}}
\nc{\btred}[1]{\textcolor{red}{\bf #1}}
\nc{\btblue}[1]{\textcolor{blue}{\bf #1}}
\nc{\btgreen}[1]{\textcolor{green}{\bf #1}}
\nc{\btpurple}[1]{\textcolor{purple}{\bf #1}}
\nc{\NN}{{\mathbb N}}
\nc{\ncsha}{{\mbox{\cyr X}^{\mathrm NC}}} \nc{\ncshao}{{\mbox{\cyr
X}^{\mathrm NC}_0}}

\newcommand{\delete}[1]{}

\nc{\mlabel}[1]{\label{#1}}
\nc{\mcite}[1]{\cite{#1}}
\nc{\mref}[1]{\ref{#1}}
\nc{\meqref}[1]{\eqref{#1}}
\nc{\mbibitem}[1]{\bibitem{#1}}

\delete{
\nc{\mlabel}[1]{\label{#1}{\hfill \hspace{1cm}{\bf{{\ }\hfill(#1)}}}}
\nc{\mcite}[1]{\cite{#1}{{\bf{{\ }(#1)}}}}
\nc{\mref}[1]{\ref{#1}{{\bf{{\ }(#1)}}}}
\nc{\meqref}[1]{\eqref{#1}{{\bf{{\ }(#1)}}}}
\nc{\mbibitem}[1]{\bibitem[\bf #1]{#1}}
}
\font\cyr=wncyr10 
\font\scyr=wncyr6
\nc{\sha}{{\mbox{\scyr X}}}
\nc{\shap}{{\mbox{\cyrs X}}} 
\nc{\shpr}{\diamond}    
\nc{\shp}{\ast} \nc{\shplus}{\shpr^+}
\nc{\shprc}{\shpr_c}    
\nc{\dep}{\mrm{dep}} \nc{\lc}{\lfloor} \nc{\rc}{\rfloor}
\nc{\db}{\leq_{\rm db}} \nc{\bfk}{\bf k} \nc{\RR}{\mathbb{R}}

\font\cyr=wncyr10 \font\cyrs=wncyr7
\nc{\li}[1]{\textcolor{red}{#1}}
\nc{\lir}[1]{\textcolor{red}{Li:#1}}
\nc{\yi}[1]{\textcolor{blue}{Yi: #1}}
\nc{\xing}[1]{\textcolor{purple}{Xing:#1}}
\nc{\revise}[1]{\textcolor{red}{#1}}
\nc{\q}[1]{\textcolor{blue}{Qi: #1}}

\providecommand{\dt[1]}{\Delta_{[#1]}}   \providecommand{\loc}{{\rm loc}}

\NewDocumentCommand{\sint}{e{_^}}{\mathop{\textstyle\int}\nolimits_{\mkern-6mu #1}\IfNoValueTF{#2}{}{^{#2}}}  
\newcommand{\bcdot}{\mathbin{\scalebox{1.5}{$\cdot$}}}
\newcommand{\Bcdot}{\raisebox{-0.3ex}{$\scriptstyle\bcdot$}}

\begin{document}

\title[Random Dynamics of Non-commutative Rough Differential Equations]{Random Dynamical Systems and Invariant Manifolds for Non-commutative Rough Differential Equations}

\author{Xing Gao}
\address{School of Mathematics and Statistics, Lanzhou University,
Lanzhou, 730000, China; Gansu Provincial Research Center for Basic Disciplines of Mathematics and Statistics, Lanzhou, 730070, China
}
\email{gaoxing@lzu.edu.cn}

\author{Jiaqi Liu}
\address{School of Mathematics and Statistics, Lanzhou University
Lanzhou, 730000, China
}
\email{jiaqiliu2025@lzu.edu.cn}

\date{\today}
\begin{abstract}
We study non-commutative rough differential equations on the
self-adjoint part of a finite-dimensional tracial $C^*$-algebra with
constant filtration. For a geometric product rough path cocycle of H\"older
exponent $1/3<\gamma\leq 1/2$, we construct a measurable two-sided
cocycle of $C^2$-diffeomorphisms. We estimate
the first two variations and use time reversal to bound the inverse
derivative. Under moment assumptions on the driver and a given
stationary point, we obtain a tempered bound on the nonlinear
remainder. For an ergodic base and under the respective spectral
hypotheses, we obtain local stable and unstable manifolds with
exponential tracking in continuous time and a center manifold for
a modified sampled cocycle whose one-step map agrees locally with
the original map. As an application of our results, we construct geometric product
rough path cocycles from Hermitian matrices and establish the
existence of local invariant manifolds for the resulting
matrix-valued non-commutative rough differential equations.
\end{abstract}

\makeatletter
\@namedef{subjclassname@2020}{\textup{2020} Mathematics Subject Classification}
\makeatother
\subjclass[2020]{
46L53, 
60L20, 
60L99, 
37H10, 
37H15, 
37H30. 
}

\keywords{non-commutative rough differential equations, product rough paths, random dynamical systems, invariant manifolds.}

\maketitle

\tableofcontents

\setcounter{section}{0}

\allowdisplaybreaks

\section{Introduction}
\label{sec:introduction}

\subsection{Motivation and the stability problem}

Which perturbations of a Hermitian matrix decay in forward time
under a given driving signal, and which decay in backward time?
Even a single driving direction can produce stable, unstable and
neutral modes. To see this, take
$H=\operatorname{diag}(1,-1)$ and consider the smooth equation
\[
 \dot Y_t=\tfrac12\bigl(e^{iY_t}H+He^{-iY_t}\bigr).
\]
The matrix $a_*=(\pi/2)I_2$ is an equilibrium. Since $a_*$ is scalar,
the first variation $K_t$ at $a_*$ satisfies
\[
 \dot K_t=-\tfrac12(K_tH+HK_t),
 \qquad
 K_t=\begin{pmatrix}e^{-t}u&v\\ \bar v&e^t w\end{pmatrix}
 \quad\text{if}\quad
 K_0=\begin{pmatrix}u&v\\ \bar v&w\end{pmatrix}.
\]
The diagonal directions have Lyapunov exponents $-1$ and $1$.
On the off-diagonal subspace the left and right products cancel,
giving exponent zero. Our aim is to pass from this linear picture
to manifolds of initial states for nonlinear equations driven by
rough signals in several non-commuting directions.

We study this problem on the real space $\E$ of self-adjoint elements
of a finite-dimensional unital $C^*$-algebra $\A$ with faithful tracial
state $\varphi$.The associated non-commutative rough differential equation is given by~\eqref{eq:main-nc-rde} below. 
For the dynamical results we take the factors in $\mathbf F_5$, the
class of Fourier transforms of measures with finite moments through
order five. The example above uses $X_t=tH$ and the symmetrization
of $e^{iy}\otimes I_2$.
We equip the self-adjoint signal $X$ with a product L\'evy area
$\mathbb X$ and assume that $\mathbf X=(X,\mathbb X)$ is a geometric
$\gamma$-H\"older product rough path, $1/3<\gamma\leq 1/2$. We work
with the constant filtration $\A_t=\A$ and take the domain of each
$\mathbb X_{s,t}$ to be the full projective tensor product
$\A\widehat\otimes\A$. The same domain is then available for both
forward and reversed increments. 

The choice of the constant filtration is natural from the
perspective of random dynamical systems. Indeed, we seek to
construct a solution cocycle on the entire state space $\E$,
allowing arbitrary self-adjoint initial values at every starting
time and perturbations in every self-adjoint direction.
Within the adapted framework of~\cite{DeyaSchott2013}, this
requires $\E\subseteq\A_s$ for every starting time $s$.
Since $\A=\E+i\E$, it follows that $\A_s=\A$.
Moreover, the constant filtration ensures that the algebraic
structure underlying the rough integral is preserved under
time shifts and time reversal, both of which play a fundamental
role in the construction of the two-sided solution cocycle
and the study of its invariant manifolds.

Near a stationary solution, the key is to control the error of
linearization over successive time intervals. Both the reference
state and the driving rough path change when the time origin shifts.
We seek estimates in terms of these two quantities that can be
iterated along the stationary orbit.

\subsection{From free stochastic calculus to product rough paths}
Equations with left and right coefficients arise naturally in free
probability. Voiculescu's work on sums of free random
variables~\cite{Voiculescu1986} helped establish a calculus of distributions
in this setting, described in detail by Nica and
Speicher~\cite{Nica2006}. For free Brownian motion, Biane and
Speicher~\cite{BianeSpeicher1998} defined integrals with respect to free Brownian motion, and proved
operator-norm estimates and It\^o formulas.

Lyons' rough path theory~\cite{Lyons1998,Lyons2002,Lyons2007}
achieves continuity of the solution map by enhancing the driving
signal with iterated integrals.
Gubinelli~\cite{Gubinelli2004} formulated rough integration in terms
of paths whose increments admit a local expansion in those of the
driver. This controlled path formulation, developed systematically
in~\cite{FH20}, also allows one to treat irregularity in a spatial
variable, as in Hairer's work on stochastic equations of Burgers
type~\cite{Hairer2011}.

For free Brownian motion, the choice of tensor norm proved decisive.
Capitaine and Donati-Martin~\cite{CapitaineDonati2001} constructed
a tensor L\'evy area in the spatial tensor product.
Victoir~\cite{Victoir2004} showed that a L\'evy area in the projective tensor
product does not exist in this model. Deya and
Schott~\cite{DeyaSchott2013} used the multiplication in the algebra to
formulate the second level as an operator on biprocesses. For a
smooth path their product L\'evy area is
\[
 \mathbb X_{s,t}[U]=\sint_s^t (U\sharpact X_{s,r})\,dX_r,
\,\text{ where }\,  X_{s,r}=X_r-X_s.
\]
For a rough path, the product Chen identity~\eqref{eq:product-chen}
retains the order of the factors when the interval is split.
The projective tensor product now serves as the domain of
$\mathbb X_{s,t}$, whose values lie in $\A$. This distinction
explains why the second level is suited to two-sided multiplication.

Deya and Schott subsequently constructed a product L\'evy area for
$q$-Brownian motion with $0\leq q<1$~\cite{Deya2018} and derived
product formulas for multiple integrals in $q$-Wiener
chaoses~\cite{Deya2018ECP}. They also studied integration against
non-commutative fractional Brownian motion~\cite{Deya2019}.
For Hermitian fractional Brownian motion with Hurst index $H>1/3$,
Deya~\cite{DeyaMatrix2020} identified the product integral with the
rough integral obtained from the matrix entries. Gilliers and
Bellingeri~\cite{Gilliers2022} studied the operators associated with
iterated integrals of smooth algebra-valued paths and their role in
Taylor expansions. Schott~\cite{Schott2024} surveyed the relation
between rough paths and non-commutative probability. Our use of this
calculus is finite-dimensional. We assume that the enhanced signal
is given and study the dynamics that it generates.

\subsection{Random dynamical systems and invariant manifolds}

Two probability structures enter the problem. The trace $\varphi$
describes the law of an element of $\A$. A separate probability space
$(\Omega,\mathcal F,\mathbb P)$ carries the random driver, and all
moment conditions refer to the usual $L^p(\Omega)$
spaces~\cite{JP2004}. Over a measure-preserving flow
$\{\theta_t\}_{t\in\mathbb R}$, the defining relation for a random
dynamical system~\cite{Arnold1998,Walter1982} is the restart identity
\[
 \Phi(t+s,\omega,a)=\Phi(t,\theta_s\omega,\Phi(s,\omega,a)).
\]
At a stationary point, the multiplicative
ergodic theorem of Oseledets~\cite{Oseledets1968} separates tangent
directions according to their exponential growth rates. The nonlinear
problem is to realize these directions by manifolds of initial states.
Boxler~\cite{Boxler1989} developed a stochastic center manifold theory.
Mohammed and Scheutzow~\cite{MohammedScheutzow1999} constructed
stable and unstable manifolds near hyperbolic stationary solutions of
stochastic differential equations.

For rough differential equations, Bailleul, Riedel and
Scheutzow~\cite{BRS2017} showed how a shift identity for the enhanced
signal gives the solution maps the measurable cocycle property
(see also~\cite{Mackey1966} for the ergodic-theoretic background).
In our setting the shift must transport the product area as well as
the increments of $X$ (Definition~\ref{def:product-rp-cocycle}).
Neam\c{t}u and Kuehn~\cite{NeamtuKuehn2021} constructed rough center
manifolds by a discretized Lyapunov--Perron method. Ghani Varzaneh and
Riedel~\cite{GhaniRiedel2023,center2025} established invariant manifold
theorems on fields of Banach spaces. They obtained stable, unstable
and center manifolds for rough differential equations near stationary points in~\cite{GhaniRiedel2026}. Gao and Liu~\cite{GaoLiu2026}
studied analogous questions for equations with drift driven by
controlled rough paths.

The aforementioned developments provide a natural motivation
for studying random dynamical systems and invariant manifolds
in the setting of non-commutative rough differential equations.
However, the passage from classical rough differential
equations to their non-commutative counterparts introduces
additional analytic and algebraic difficulties. In particular,
the driving signal acts through both left and right
multiplication, and its second level is an operator-valued
product L\'evy area. Consequently, the differentiation of
the solution map requires careful control of the order of
multiplication and of the contractions involving the product
L\'evy area and its adjoint. Furthermore, the study of
invariant manifolds requires quantitative estimates for
the linearized equation, its inverse and the nonlinear
remainder along stationary orbits. These considerations
lead us to the following questions.
\begin{enumerate}[label=\textup{(\roman*)},leftmargin=*]
\item Under what conditions does a non-commutative rough
differential equation generate a differentiable random dynamical system?

\item How can one derive quantitative estimates for the
solution map and its derivatives directly in terms of the
driving product rough path?

\item Under what conditions do local stable, unstable and
center manifolds exist near a stationary point of the
resulting random dynamical system?
\end{enumerate}

We address these questions within the framework of
non-commutative controlled rough paths and apply the
resulting theory to matrix-valued non-commutative rough
differential equations.

\subsection{Main results}\mlabel{subsec:mainresult}  
The main objective of this paper is to develop a pathwise
approach to the study of random dynamical systems and invariant
manifolds generated by non-commutative rough differential
equations. A central difficulty is to derive quantitative
estimates for the solution maps and their derivatives that
respect the non-commutative multiplication. These estimates must be sufficiently strong to verify the
integrability and regularity conditions required by the
multiplicative ergodic theorem and the invariant manifold
theorems. 

Our main results and contributions are summarized as follows.
\begin{enumerate}[label=\textup{(\roman*)},leftmargin=*]

\item \textbf{Initial-value differentiability and quantitative
estimates.}
For a self-adjoint coefficient of order $5$, we establish the
twice continuous Fr\'echet differentiability of the solution
map of~\eqref{eq:main-nc-rde} with respect to the initial
value and characterize its first and second derivatives by
the corresponding variational equations. By developing a
time-reversal argument for geometric product rough paths,
we further prove that the solution maps are
$C^2$-diffeomorphisms.
In particular, we obtain quantitative bounds for the first
two derivatives and the inverse of the first derivative in
terms of the initial radius and the product rough path norm.
These estimates provide the analytic foundation for our
subsequent study of random dynamical systems.
See Propositions~\ref{thm:first-differentiability},
\ref{thm:derivative-lipschitz},
\ref{prop:second-differentiability}
and~\ref{thm:flow-diffeomorphism}.

\item \textbf{Generation of random dynamical systems.}
We introduce the notion of a product rough path cocycle
and establish the compatibility of non-commutative rough
integration with time shifts. Then we prove that a geometric
product rough path cocycle generates a measurable two-sided
$C^2$-random dynamical system on $\E$.
Moreover, on every bounded set of initial values, the
derivatives of the solution cocycle satisfy quantitative
bounds of the form
\[
 \exp(Q_{T,R}(\|\mathbf X(\omega)\|_{\gamma;[0,T]})),
\]
where $Q_{T,R}$ is a deterministic polynomial.
The polynomial dependence of the logarithm of these bounds
allows us to verify the required logarithmic integrability
under suitable moment assumptions.
See Theorem~\ref{thm:solution-cocycle}
and Corollary~\ref{cor:C2-rds}.

\item \textbf{Lyapunov exponents and local invariant manifolds.}
Suppose that the base dynamical system is ergodic and that
the solution cocycle admits a stationary point $Y$.
Under suitable moment assumptions on $Y$ and the driving
product rough path, we establish the Oseledets splitting
of the linearized cocycle and derive a tempered estimate
for the nonlinear remainder of the time-$t_0$ map.
Under the respective hypotheses on the Lyapunov exponents, we obtain local stable, unstable and center manifolds of class $C^1$ near the
stationary point. In particular, we establish exponential
convergence to the stationary orbit in continuous time
along the stable and unstable manifolds in the forward
and backward time directions, respectively.
The center manifold is invariant under a modified sampled
cocycle whose one-step map coincides locally with that of
the original cocycle.
See Proposition~\ref{thm:operator-met},
Theorems~\ref{thm:local-stable-manifold},
\ref{thm:local-unstable-manifold}
and~\ref{thm:local-center-manifold},
Corollary~\ref{cor:continuous-stable-manifold}
and Remark~\ref{rmk-unsta}.

\item \textbf{Applications to matrix-valued non-commutative
rough differential equations.}
As an application of our general theory, we construct
geometric product rough path cocycles on the space of
Hermitian matrices. More precisely, given fixed Hermitian
matrices $H_1,\ldots,H_d$ and a geometric rough path
cocycle $\mathbf B=(B,\mathbb B)$, we define
\[
 X_t:=\sum_{i=1}^d H_i B_t^i,
 \qquad
 \mathbb X_{s,t}[U]
 :=\sum_{i,j=1}^d
 (U\sharpact H_i)H_j\,\mathbb B_{s,t}^{i,j}.
\]
We prove that this construction preserves geometricity
and the cocycle property. Consequently, the resulting
matrix-valued non-commutative rough differential equation
generates a random dynamical system and admit local invariant
manifolds under the corresponding moment conditions and assumptions
on the Lyapunov exponents at a given stationary point. 
See Propositions~\ref{prop:matrix-product-lift}
and~\ref{ex:prop-cocycle},
and Corollary~\ref{cor:matrix-manifolds}.
\end{enumerate}

\smallskip\noindent
{\bf Outline of paper.}
Section~\ref{sec:preli} develops the controlled biprocess estimates,
starting with Proposition~\ref{prop:controlled-composition}.
Subsections~\ref{sec:wellposedness} and~\ref{sec:differentiability}
establish the initial-value estimates and the inverse flow
(Propositions~\ref{prop:initial-lipschitz}--\ref{thm:flow-diffeomorphism}).
Subsections~\ref{subsec:solution-cocycle} and~\ref{sec:stationary-met}
pass from the solution cocycle (Theorem~\ref{thm:solution-cocycle})
to the Lyapunov splitting (Proposition~\ref{thm:operator-met}).
Section~\ref{sec-manifolds} proves the stable, unstable and center
manifold theorems (Theorems~\ref{thm:local-stable-manifold},
\ref{thm:local-unstable-manifold} and~\ref{thm:local-center-manifold}).
Section~\ref{sec:examples} applies these results to Hermitian matrix
equations (Corollary~\ref{cor:matrix-manifolds}).
 
\smallskip\noindent
\textbf{Notation.}
We use $\mathbb N$, $\mathbb N_0:=\{0\}\cup\mathbb N$, $\mathbb C$, and $\mathbb R$
for the sets of positive integers, nonnegative integers, complex numbers, and real numbers,
respectively. All spaces are Banach spaces, and $\mathcal L(V,W)$ denotes
the space of bounded linear maps from $V$ to $W$. We denote by $C(V,W)$ the space of continuous maps from $V$ to $W$. When no confusion can
arise, we write $\|\cdot\|$ for the relevant Banach-space norm. For $k\in\mathbb N_0$, let $C^k(V,W)$ denote the space of $k$ times continuously Fr\'echet differentiable maps from $V$ to $W$. We write $C_b^k(V,W)$ for the subspace of all $f\in C^k(V,W)$
such that $D^j f$ is bounded for every $0\le j\le k$, with the convention that $D^0f:=f$. 
For a continuous path $X:[0,T]\to V$, we denote its increment over
$[s,t]$ by $X_{s,t}:=X_t-X_s$, and set $\dt{0,T}:=\{(s,t):0\le s\le t\le T\}$. 

\section{Product rough paths and non-commutative coefficients}\mlabel{sec:preli}
In this section, we introduce the basic tools of product rough path calculus and establish the
coefficient estimates needed to study the non-commutative rough differential equation~\eqref{eq:main-nc-rde}, stated in the next section, and its first two variations.

\subsection{Product rough paths and controlled (bi)processes}\label{sec:nc-preliminaries}
This subsection introduce the product L\'evy area, the controlled processes and biprocesses used to define the
rough integral.

Throughout this paper, let $(\mathcal H,\|\cdot \|_{\mathcal H})$ be a complex Hilbert space and $(\mathcal B(\mathcal H),\|\cdot\|_{\mathcal B(\mathcal H)})$ the algebra of bounded linear operators on $\mathcal H$. Let $(\A,\varphi)$ be a non-commutative probability space~\cite{Nica2006}, i.e., $(\mathcal A,\cdot )\subseteq\mathcal B(\mathcal H)$
is a finite-dimensional unital $C^*$-algebra with the operator
norm, and $\varphi$ is a faithful tracial state on $\mathcal A$. We equip 
\[
\E:=\{a\in\mathcal A: a^*=a\}
\]
with the operator norm
\[
\|a\|:=\|a\|_{\E}
:= \|a\|_{\mathcal B(\mathcal H)}
:= \sup_{\xi \in \mathcal H , \|\xi\|_{\mathcal H}=1}
  \|a(\xi)\|_{\mathcal H},
\qquad \forall a \in \E,\]
and regard it as a finite-dimensional real Banach space. 
We consider non-commutative rough differential equations driven by a self-adjoint $\gamma$-H\"older continuous path \(X:[0,T]\to \E\), where $\gamma\in(1/3,1/2]$. That is, 
\begin{align}~\label{NC-diff-eq}
dY_t=\sum_{i=1}^{m}f_i(Y_t)\cdot dX_{t}\cdot g_i(Y_t),\qquad Y_0\in \E,
\end{align}
where $$Y:[0,T]\to \E,\qquad X:[0,T]\to \E,\qquad f_i,g_i\in \mathcal P\cup \mathbf F_3,$$ with $g_i=f_i  ^*\text{ or } f_{m-i+1}^*$ for any $i=1,\ldots, m.$  Here, $\mathcal P$ is the space of complex polynomials, and 
\[\mathbf F_k:=\left\{f:\mathbb R\to \mathbb C:f(x)=\sint_{\mathbb R}e^{i x\xi}\mu_f (d\xi) \text{ with } \sint_{\mathbb R}|\xi|^i\mu_f(d\xi)<\infty, \text{ for all } i=0,\ldots,k\right\}\]
endow with the norm 
\begin{align*}
\|f\|_k:=\sum_{i=0}^k \sint_{\mathbb R}|\xi|^i \mu_f(d\xi),\qquad \forall f\in \mathbf F_k.
\end{align*}
For each $f\in \mathcal P \cup \mathbf F_k$ and $a\in\E$, as in~\cite{DeyaSchott2013}, the operator $f(a)\in\mathcal A$ is defined by functional calculus. 
More precisely, if $f\in\mathcal P$ is given by
$f(x)=\sum_{j=0}^d \kappa_jx^j$, then define
\[
    f(a):=\sum_{j=0}^d \kappa_j a^j.
\]
If $f\in\mathbf F_k$, then define
\[
    f(a):=\int_{\mathbb R}e^{\mathrm i\xi a}\,\mu_f(d\xi).
\]
Throughout the remainder of this paper, we use the same symbol
$f$ to denote the induced map 
$$f : \E \longrightarrow \mathcal A,\qquad   a\longmapsto f(a).$$ 

Following~\cite{DeyaSchott2013}, we adopt the following notation.
\begin{enumerate}
\item  The projective tensor product (i.e., the completion of $\A\otimes \A$) is denoted by $(\A\widehat\otimes\A,\|\cdot \|_{\A\widehat\otimes\A})$, where
\begin{align*} 
\norm{U}_{\A\widehat\otimes\A}:=
\inf
\left\{
\sum_{j=1}^n\norm{a_j}\norm{b_j}:
U=\sum_{j=1}^n a_j\otimes b_j
\right\},\qquad \forall U\in\A\widehat\otimes\A.
\end{align*}
\item For $a,b,c,d,x,y\in\A$, 
\begin{align}~\label{eq:config-two-product}
(a\otimes b)\cdot(c\otimes d)
:=
ac\otimes db,
\qquad
(a\otimes b)^*
:=
b^*\otimes a^*.
\end{align}
\begin{align*} 
(a\otimes b)\sharpact x
:=
axb=:x\sharpact(a\otimes b),\qquad
x\sharpact(a\otimes b\otimes c)
:=
(axb)\otimes c,
\qquad
(a\otimes b\otimes c)\sharpact x
:=
a\otimes(bxc).
\end{align*}
\item All these operations extend continuously to the corresponding projective tensor products. The continuity follows directly from
\begin{align*}
\norm{U\sharpact x}=\norm{\sum_i a_i x b_i}\le \sum_i \norm{a_i} \norm{x} \norm{b_i},\qquad \forall U=\sum_i a_i\otimes b_i \in \mathcal A\widehat{\otimes}\mathcal A,
\end{align*}
that is, 
\begin{align}\label{eq:sharp-bound}
\norm{U\sharpact x}
\le
\norm{U}_{\A\widehat\otimes\A}\norm{x},\qquad \forall U\in \mathcal A\widehat{\otimes}\mathcal A,
\end{align}
and similarly 
\begin{align*}
\norm{\widetilde{U}\sharpact x}_{\A \widehat\otimes\A}\le \norm{\widetilde{U}}_{\mathcal A\widehat{\otimes}\mathcal A\widehat{\otimes}\mathcal A} \norm{x},\qquad \widetilde{U}\in \mathcal A\widehat{\otimes}\mathcal A\widehat{\otimes}\mathcal A.
\end{align*}
Here, we denote the completion of $\mathcal A\otimes \mathcal A \otimes \mathcal A$ by $(\mathcal A\widehat{\otimes}\mathcal A\widehat{\otimes}\mathcal A,\|\cdot\|_{\mathcal A\widehat{\otimes}\mathcal A\widehat{\otimes}\mathcal A})$. 
We write $$(\mathcal A \widehat \otimes \mathcal A)^*=\{U\in \mathcal A\otimes \mathcal A: U^*=U\}.$$
\end{enumerate}

Next, we recall the step-two enhancement for the driver $X$.

\begin{definition}~\cite{DeyaSchott2013}~\label{def:global-product-area}
Let $X:[0,T]\to \E$ be a $\gamma$-H\"older path. A family of bounded linear operators
\begin{align*} 
\mathbb X_{s,t}\in
\mathcal L\bigl(
\mathcal A\widehat\otimes\mathcal A,
\mathcal A
\bigr),
\qquad \forall (s,t)\in \dt{0,T},
\end{align*}
is called a (full-domain) {\bf product L\'evy area} above $X$ if
\begin{enumerate}
\item 
there exists a constant $C>0$ such that
\begin{align*} 
\|\mathbb X_{s,t}\|_{\mathcal L(
\mathcal A\widehat\otimes\mathcal A,\mathcal A)}
\le C|t-s|^{2\gamma},\qquad \forall (s,t)\in\dt{0,T};
\end{align*}

\item 
for every \(0\le s\le u\le t\le T\),
\begin{align}~\label{eq:product-chen}
\mathbb X_{s,t}[U]
=
\mathbb X_{s,u}[U]
+
\mathbb X_{u,t}[U]
+
\bigl(U\sharp X_{s,u}\bigr)X_{u,t},\qquad \forall U\in\mathcal A\widehat\otimes\mathcal A,
\end{align}
and we extend continuously to the projective tensor product. 
\end{enumerate}
\end{definition}

The pair $\mathbf X=(X,\bbX)$ is called a {\bf product rough path}. As in~\cite{DeyaSchott2013}, the adjoint product area is
\[\bbX_{s,t}^*[U]
:=
\bbX_{s,t}[U^*]^*,\qquad 
\forall (s,t)\in\Delta_{[0,T]},\, U\in \A \widehat\otimes \A.
\]
We denote the space of all such $\gamma$-H\"older product rough paths by $\mathcal D^\gamma([0,T], \E)$ and define the norm $\|\cdot\|_{\gamma;[0,T]}$ by
\begin{equation}~\label{eq:roughness-size}
\|\mathbf X\|_{\gamma;[0,T]}
:=\norm{X}_{\gamma;[0,T]}+\norm{\bbX}_{2\gamma;[0,T]}^{1/2},\qquad \forall \mathbf X\in \mathcal D^\gamma([0,T], \E),
\end{equation}
where
\[\|X\|_{\gamma;[0,T]}
:=
\sup_{0\le s<t\le T}
\frac{\|X_{s,t}\|}{|t-s|^\gamma},
\qquad
\norm{\bbX}_{2\gamma;[0,T]}
=
\sup_{0\le s<t\le T}
\frac{
\norm{\bbX_{s,t}}_{\cL(\A\widehat\otimes\A,\A)}
}{
\abs{t-s}^{2\gamma}
}.\]

\begin{definition}~\cite{DeyaSchott2013}~\label{rmk-geo}
A product rough path $\mathbf X=(X,\bbX)$ on $[0,T]$ is called {\bf geometric} if
there is a sequence of smooth self-adjoint paths $X^n$ (i.e., $(X^n)^*=X^n$) such that
\[
\norm{X^n-X}_{\gamma;[0,T]}
+
\norm{\bbx^n-\bbX}_{2\gamma;[0,T]}
\to 0, \qquad \text{ as }n\to \infty.
\]
\end{definition}

\begin{remark}
We assume that the driving path $X$ in~\eqref{NC-diff-eq} is equipped with such a product L\'evy area in the sense of Definition~\ref{def:global-product-area}. This corresponds to the constant-filtration case $\mathcal A_t=\mathcal A$ in the framework of~\cite{DeyaSchott2013}. 
More specifically, Definition~\ref{def:global-product-area} is the fixed-algebra specialization of the product L\'evy area framework introduced in~\cite[Definition~4.4]{DeyaSchott2013}. In particular, the underlying algebra does not depend on time, and the adaptedness requirements in their controlled path framework are automatically satisfied.
\end{remark}

The concept of a random dynamical system is recalled as follows.
\begin{definition}~\cite{Walter1982}~\label{def:metric-dynamical-system}
An {\bf invertible measure-preserving dynamical system} is a quadruple $(\Omega,\mathcal F,\\ \mathbb P,\{\theta_t\}_{t\in\mathbb R})$, where $(\Omega,\mathcal F,\mathbb P)$ is a probability space and $\{\theta_t\}_{t\in\mathbb R}$ is a family of measurable maps $\theta_t:\Omega\to \Omega$ satisfying

\begin{enumerate}
\item $\theta_0=\mathrm{id}_{\Omega}$;

\item $\theta_{t+s}=\theta_t\circ\theta_s$ for all $s,t\in\mathbb R$;

\item the map $\theta : \mathbb{R}\times \Omega\to \Omega, (t,\omega)\mapsto\theta_t\omega$ is $(\mathcal B(\mathbb R)\otimes\mathcal F,\mathcal F)$-measurable; 

\item $\mathbb P\circ\theta_t^{-1}=\mathbb P$ for all $t\in\mathbb R$.
\end{enumerate}
Moreover, if every $\theta_t$ with $t\ne0$ is ergodic, the system is called {\bf ergodic}.
\end{definition}

Following~\cite{JP2004}, for $1\le p<\infty$, let $L^p(\Omega)$ denote the space of
all real-valued random variables $f$ satisfying
\[
 \|f\|_{L^p(\Omega)}
 :=\left(\sint_\Omega |f(\omega)|^p
 \,\dd\mathbb P(\omega)\right)^{1/p}<\infty.
\]
In particular, we denote by $L^1(\Omega)$ the space of all integrable
real-valued random variables on $(\Omega,\mathcal F,\mathbb P)$. 

\begin{definition}\label{def:prelim-measurable-cocycle}~\cite{BRS2017,Mackey1966}
Let $\E$ be a finite-dimensional Banach space and $(\Omega,\mathcal F,\mathbb P,\{\theta_t\}_{t\in\mathbb R})$ be an invertible measure-preserving dynamical system.
\begin{enumerate}
\item~\label{it-def:prelim-measurable-cocycle} A measurable map
\begin{align*}
\Phi:\mathbb R \times\Omega\times \E\to \E
\end{align*}
is called a {\bf measurable cocycle} over $\{\theta_t\}_{t\in\mathbb{R}}$ if
\begin{align*}
\Phi(t+s,\omega,a)
= \Phi\bigl(t,\theta_s\omega,\Phi(s,\omega,a)\bigr), \qquad \forall s,t\in \mathbb{R},\,\omega\in \Omega,\,a\in \E.
\end{align*}

\item~\label{it-def:prelim-Ck-cocycle} Moreover, for fixed nonnegative integer $k$ and all $(t,\omega)\in \mathbb{R}\times \Omega$, if $$\Phi(t,\omega,\cdot):\E \to \E, \qquad a\mapsto \Phi(t,\omega,a)$$ belongs to $C^k(\E, \E)$, then $\Phi$ is called a {\bf $C^k$-cocycle}. 

\item A measurable cocycle $\Psi$ is called a {\bf linear cocycle on $\E$} if $\Psi(t,\omega,\cdot)\in \mathcal L(\E, \E) $ for every $(t,\omega)\in \mathbb{R}\times \Omega$. 
\end{enumerate}
\end{definition}

The notion of a (random) rough path cocycle was introduced in~\cite{BRS2017}. Next, we introduce the non-commutative version of this concept.

\begin{definition}
\label{def:product-rp-cocycle}
Let $(\Omega,\mathcal F,\mathbb P,\{\theta_t\}_{t\in\mathbb R})$ be an invertible measure-preserving dynamical system. A {\bf (random) product rough path cocycle} is a measurable map
$$\mathbf X:\Omega\to \mathcal D^\gamma(\mathbb R, \E),\qquad \omega
\longmapsto
\mathbf X(\omega)$$
satisfying, for every $U\in \mathcal A\hat{\otimes}\mathcal A$ and all
$s,t\in\R$ with $t\ge0$,
\begin{equation}~\label{eq:product-cocycle}
X_{s,s+t}(\omega)
=
X_{0,t}(\theta_s\omega),\qquad \bbX_{s,s+t}[U](\omega)=\bbX_{0,t}[U](\theta_s\omega).
\end{equation}
In particular, we call $\mathbf X$ a {\bf geometric product rough path cocycle} if, 
for every $\omega\in\Omega$, $\mathbf X(\omega)$ is a geometric product rough path and~\eqref{eq:product-cocycle} holds.
\end{definition}

For each $\omega\in \Omega$, $\mathbf X(\omega)$ is a product rough path and $\mathbf X_{s,s+t}(\omega)=\mathbf X_{0,t}(\theta_s \omega)$. 
For $\eta>0$, set
\begin{align*}
\mathcal C_1^\eta([0,T];V)
&:=\biggl\{
h\in C([0,T];V):
\sup_{\substack{s,t\in [0,T]\\s<t}}
\frac{\|h_t-h_s\|}{|t-s|^\eta}<\infty
\biggr\},\\
\mathcal C_2^\eta([0,T];V)
&:=\biggl\{
R\in C(\Delta_{[0,T]};V):
\sup_{\substack{s,t\in [0,T]\\s<t}}
\frac{\|R_{s,t}\|}{|t-s|^\eta}<\infty \text{ and }R_{t,t}=0, \forall t\in [0,T]
\biggr\}.
\end{align*}

We now recall the step-two non-commutative controlled paths.  

\begin{definition}~\cite{DeyaSchott2013}
\label{def:controlled-process}
Let $\mathbf X=(X,\bbX)\in \mathcal D^\gamma([0,T], \E)$. 
\begin{enumerate}
\item The pair~$(Y,Y^X)$ is called a {\bf controlled process} over $X$ if
\begin{align*} 
Y_{s,t}
=
Y_s^X\sharpact X_{s,t}
+
Y^\flat_{s,t},
\end{align*}
with
\[
Y\in \mathcal C_1^\gamma([0,T];\A),
\qquad
Y^X\in \mathcal C_1^\gamma([0,T];\A\widehat\otimes\A),
\qquad
Y^\flat\in \mathcal C_2^{2\gamma}([0,T];\A).\]
The space of such processes is denoted by $\cQ_X([0,T])$ and equipped with the following norm
\begin{equation}\label{eq:controlled-norm}
\begin{aligned}
\norm{(Y,Y^X)}_{\cQ_X([0,T])}
&=\norm{Y}+
\norm{Y}_{\gamma;[0,T]}+\norm{Y^X}+\norm{Y^X}_{\gamma;[0,T]}+\norm{Y^\flat}_{2\gamma;[0,T]}.
\end{aligned}
\end{equation}
Denote by $\cQ_X^*([0,T])$ the closed real subspace of $\cQ_X([0,T])$ consisting of all pairs $(Y,Y^X)$ such that 
both $Y_t$ and $Y_t^X$ are self-adjoint for every $t\in[0,T]$. 
\item~\label{it2-controlled-process}  The triple~$(U,U^{X,1},U^{X,2})$ is called a {\bf controlled biprocess} over $X$ if
\begin{align*} 
U_{s,t}
=
X_{s,t}\sharpact U_s^{X,1}
+
U_s^{X,2}\sharpact X_{s,t}
+
U^\flat_{s,t},
\end{align*}
where
\[
U\in \mathcal C_1^\gamma([0,T];\A\widehat\otimes\A),
\qquad
U^{X,1},U^{X,2}\in \mathcal C_1^\gamma([0,T];\A^{\widehat\otimes3}),
\qquad
U^\flat\in \mathcal C_2^{2\gamma}([0,T];\A\widehat\otimes\A).\]
The corresponding space is denoted by $\bcQ_X([0,T])$ and is endowed with the norm 
\begin{align*}
\norm{(U,U^{X,1},U^{X,2})}_{\bcQ_X([0,T])}
&=\norm{U}+
\sum_{j=1}^2\norm{U^{X,j}}
+
\norm{U}_{\gamma;[0,T]}
+
\sum_{j=1}^2\norm{U^{X,j}}_{\gamma;[0,T]}
+
\norm{U^\flat}_{2\gamma;[0,T]}.
\end{align*}
\end{enumerate}
\end{definition}

\begin{remark}
To simplify the notation, without causing any confusion, we write $Y$ for $(Y,Y^X)$
and $U$ for $(U,U^{X,1},U^{X,2})$, and set
    \[ \|Y\|_{\cQ_X([0,T])}:=\norm{(Y,Y^X)}_{\cQ_X([0,T])},\qquad \|U\|_{\bcQ_X([0,T])}:=\norm{(U,U^{X,1},U^{X,2})}_{\bcQ_X([0,T])}.\]
\end{remark}

The two tensor contractions are first defined in elementary
triprocesses $a\otimes b\otimes c$ by
\[
\bigl[\mathbb X_{s,t}\times \mathrm{Id}\bigr](a\otimes b\otimes c):=\mathbb X_{s,t}[a\otimes b]\,c,\qquad
\bigl[\mathrm{Id}\times \mathbb X_{s,t}^*\bigr](a\otimes b\otimes c):= a\,\mathbb X_{s,t}^*[b\otimes c],
\]
and are then extended to the whole space by continuity. 
The following result recalls the construction of the rough integral in~\cite[Proposition~4.12 and Corollary~4.13]{DeyaSchott2013}.

\begin{lemma}~\label{thm:deya-integral}
Let $\frac{1}{3}<\gamma\le \frac{1}{2}$, let $\mathbf X=(X,\mathbb X)$ be a product rough path, and let
$U\in\bcQ_X([0,T])$. Then 
\begin{enumerate}
\item there exists a unique additive map (i.e., the corresponding rough integral)  
\begin{align*} 
\cJ_{0,\raisebox{-0.3ex}{$\scriptstyle\bcdot$}}^{\mathbf X}(U\sharpact d\mathbf X)\in \mathcal C_1^{\gamma}([0,T],\mathcal A)
\end{align*}
such that
\[
\cJ_{s,t}^{\mathbf X}(U\sharpact\dd \mathbf X)-M_{s,t}^{\mathbf X}(U)=O(\abs{t-s}^{3\gamma}).
\]

\item the limit of the corrected Riemann sums
\begin{align*} 
\cJ_{s,t}^{\mathbf X}(U\sharpact\dd \mathbf X)=&\ \lim_{|\pi|\to 0}\sum_{[u,v]\in\pi}
M_{u,v}^{\mathbf X}(U)\\
:=&\ \lim_{|\pi|\to 0}\sum_{[u,v]\in\pi}\left\{U_u\sharpact (\delta X)_{u,v}+[\mathbb X_{u,v}\times \Id]U^{X,1}_u+[\Id\times \mathbb X^*_{u,v}]U^{X,2}_u\right\},
\end{align*}
where $\pi$ is any partition of $[s,t]$ with mesh $|\pi|$ tending to $0$.  Moreover, if $a\in \E$ and $\mathbf U\in \bcQ_X^*(I)$, the pair $(a+\mathcal J^{\mathbf X}(U\sharpact d\mathbf X),U)$ belongs to $\cQ_X^*(I)$. 
\end{enumerate}
\end{lemma}

\subsection{The coefficients of non-commutative rough differential equations}
\label{sec:coefficients}
In this subsection, we study some properties of the coefficients arising in non-commutative rough differential equations. If $f\in \mathbf F_1$, (resp. $f\in \mathbf F_2$), following~\cite{DeyaSchott2013}, for any $a\in \E$, define
\[\partial f(a):=\sint_0^1 d\alpha \sint_{\R} \mathrm i\xi
\left(
\e^{\mathrm i\alpha\xi a}
\otimes
\e^{\mathrm i(1-\alpha)\xi a}
\right)
\mu_f(\dd\xi)\in \mathcal A\widehat{\otimes} \mathcal A,
\]
\[\bigg(\text{resp. }
\partial^2 f(a):=-\sint_{\substack{\alpha,\,\beta\ge0\\ \alpha+\beta\le1}}\dd\alpha\,\dd\beta
\sint_{\R}\xi^2\left(
\e^{\mathrm i\alpha\xi a}
\otimes
\e^{\mathrm i\beta\xi a}
\otimes
\e^{\mathrm i(1-\alpha-\beta)\xi a}
\right)
\mu_f(d\xi) \in \mathcal A \widehat{\otimes} \mathcal A \widehat{\otimes} \mathcal A.\bigg)
\]
Higher tensor derivatives are defined by the analogous simplex formula.

\begin{lemma}~\cite[Propositions~2.9 and~2.10]{DeyaSchott2013}~\label{prop:functional-calculus-input}
Let $r\in\mathbb N$ and $f\in\mathbf F_r$.  Then $f:\E\to\A$ is $r$ times
Fr\'echet differentiable.  In particular, for $y, h, k \in \E$, 
\begin{equation}
\label{eq:first-frechet-tensor}
Df(y)[h]
=
\partial f(y)\sharpact h,\qquad D^2f(y)[h,k]
=
h\sharpact\partial^2f(y)\sharpact k
+
k\sharpact\partial^2f(y)\sharpact h,
\end{equation}
where the second identity requires $r\ge 2$. For every $0\le j\le r$, there is a constant $c_j$ such that
\[
\sup_{y\in\E}
\norm{D^jf(y)}
\le
c_j\norm{f}_{\mathbf F_j}.\]
\end{lemma}

First, we define coefficients without imposing self-adjointness as follows.

\begin{definition}
\label{def:elementary-coefficient}
An {\bf elementary coefficient of order $r$} is a map
\begin{equation}\label{eq:elementary-coefficient}
\Sigma_0:\E\to\A\widehat\otimes\A,\qquad y\mapsto \sum_{\ell=1}^{m}f_\ell(y)\otimes g_\ell(y),
\end{equation}
where $f_\ell,g_\ell\in\mathbf F_r$.
Its coefficient size is
\[
\abs{\Sigma_0}_{r}
:=
\sum_{\ell=1}^{m}
\norm{f_\ell}_{\mathbf F_r}
\norm{g_\ell}_{\mathbf F_r}.\]
\end{definition}

By~\eqref{eq:config-two-product}, we impose self-adjointness by an explicit
symmetrization.

\begin{definition}~\label{def:admissible-coefficient}
A {\bf self-adjoint coefficient of order $r$} is a map
$$
\Sigma:\E\to(\A\widehat\otimes\A)^{*},\qquad y\mapsto \frac12 \left(\Sigma_0(y)+\Sigma_0(y)^*\right),$$
where $\Sigma_0$ is an elementary coefficient of order $r$.
\end{definition}

The next result verifies the ordinary Fr\'echet regularity.

\begin{proposition}\label{prop:coefficient-frechet-bounds}
Let $\Sigma$ be a self-adjoint coefficient of order $r\ge 3$. 
\begin{enumerate}
\item~\label{213-a} The first derivative is obtained by
symmetrizing:
\begin{equation}
\label{eq:D-Sigma}
D\Sigma_0(y)[h]
=
\sum_{\ell=1}^{m}
\left[
\bigl(\partial f_\ell(y)\sharpact h\bigr)\otimes g_\ell(y)
+
f_\ell(y)\otimes
\bigl(\partial g_\ell(y)\sharpact h\bigr)
\right].
\end{equation}

\item~\label{213-b} The second derivative is obtained by symmetrizing:
\begin{equation}
\label{eq:D2-Sigma}
\begin{aligned}
D^2\Sigma_0(y)[h,k]
=&\ 
\sum_{\ell=1}^{m}
\Big[
D^2f_\ell(y)[h,k]\otimes g_\ell(y)+Df_\ell(y)[h]\otimes Dg_\ell(y)[k]\\
&\ +Df_\ell(y)[k]\otimes Dg_\ell(y)[h]+f_\ell(y)\otimes D^2g_\ell(y)[h,k]
\Big].
\end{aligned}
\end{equation}

\item~\label{213-c} We have $\Sigma\in C_b^r(\E;\A\widehat\otimes\A)$. More precisely, for $0\le j\le r$, there is a deterministic constant $C_{r,j}$ such that
\begin{equation}
\label{eq:Sigma-Cr-bound}
\sup_{y\in\E}
\norm{D^j\Sigma(y)}
\le
C_{r,j}\abs{\Sigma_0}_{r}.
\end{equation}
\end{enumerate}
\end{proposition}

\begin{proof}
\eqref{213-a}. 
For one elementary summand, the projective tensor norm gives
\begin{equation}
\label{eq:projective-elementary-bound}
\norm{a\otimes b}_{\A\widehat\otimes\A}
\le
\norm{a}\norm{b}.
\end{equation}
For any $y, h, k\in \E$, one has
\begin{align*}
D\Sigma_0(y)[h]=&\ D(\sum_{\ell=1}^{m}
f_\ell(y)\otimes g_\ell(y))[h]   \hspace{1cm}(\text{by \eqref{eq:elementary-coefficient}})\\
=&\ \sum_{\ell=1}^{m}
Df_\ell(y)[h]\otimes g_\ell (y)+f_\ell (y)\otimes (Dg_\ell(y)[h])\hspace{1cm}(\text{by the Leibniz rule})\\
=&\ \sum_{\ell=1}^{m}
\left[
\bigl(\partial f_\ell(y)\sharpact h\bigr)\otimes g_\ell(y)
+
f_\ell(y)\otimes
\bigl(\partial g_\ell(y)\sharpact h\bigr)
\right].\hspace{1cm}(\text{by \eqref{eq:first-frechet-tensor}})
\end{align*}
This proves~\eqref{eq:D-Sigma}. 

\eqref{213-b}. For $j=1,2$, bounded real-linearity of the involution gives
\[
 D^j\Sigma(y)[h_1,\ldots,h_j]
 =\tfrac12\bigl(D^j\Sigma_0(y)[h_1,\ldots,h_j]
          +D^j\Sigma_0(y)[h_1,\ldots,h_j]^*\bigr).
\]
Differentiating~\eqref{eq:D-Sigma} in direction $k$ gives
\begin{align*}
 D^2(f_\ell\otimes g_\ell)(y)[h,k]
 &=D^2 f_\ell(y)[h,k]\otimes g_\ell(y)+Df_\ell(y)[h]\otimes Dg_\ell(y)[k]\\
 &\quad+Df_\ell(y)[k]\otimes Dg_\ell(y)[h]+f_\ell(y)\otimes D^2g_\ell(y)[h,k].
\end{align*}
Summing over all elementary terms proves~\eqref{eq:D2-Sigma}. 

\eqref{213-c}. There is a constant $C$ such that 
\begin{align*}
\norm{D\Sigma_0(y)[h]}\le &\ \sum_{\ell=1}^{m}\left(\norm{Df_\ell(y)}\norm{g_\ell(y)}
+\norm{f_\ell(y)}\norm{Dg_\ell(y)}\right)\norm{h}\\
\le &\ C\sum_{\ell=1}^{m} \norm{f_\ell}_{\mathbf F_r} \norm{g_\ell}_{\mathbf F_r} \norm{h}.
\end{align*}
The same estimate applied to every term in the expansion of $D^j\Sigma_0$ proves~\eqref{eq:Sigma-Cr-bound}.  
\end{proof}

We now verify that a coefficient maps controlled processes to controlled
biprocesses.  This is the closure property which makes the equation meaningful.

\begin{proposition}
\label{prop:controlled-composition}
Let $\Sigma$ be a self-adjoint coefficient of order $3$ in the sense of Definition~\ref{def:admissible-coefficient} and let
$Y\in\cQ_X^{*}([0,T])$.  
\begin{enumerate}
\item~\label{it-1} We have $\Sigma(Y)\in\bcQ_X([0,T])$. More precisely, for each elementary term
$U=f(Y)\otimes g(Y)$ in $\Sigma(Y)$, the corresponding
triprocesses are given by
\begin{equation}\label{eq:SigmaY-leading}
U_t^{X,1}
=\left(\partial f(Y_t)\cdot Y_t^X\right)
\otimes g(Y_t), \qquad U_t^{X,2}=f(Y_t)\otimes\left(\partial g(Y_t)\cdot Y_t^X\right).
\end{equation}

\item~\label{it-2}  There exists a constant $C_\Sigma>0$, depending only on $\abs{\Sigma_0}_3$, such that
\[\norm{\Sigma(Y)}_{\bcQ_X([0,T])}
\le
C_\Sigma\left(1+\norm{Y}_{\cQ_X([0,T])}^2\right)
\left(1+\|\mathbf X\|_{\gamma;[0,T]}^2\right).\]
\end{enumerate}
\end{proposition}

\begin{proof}
\eqref{it-1}. 
For a single term $U=f(Y)\otimes g(Y)$, $f\in \mathbf F_3$ and Taylor's formula 
gives
\[f(Y_t)=f(Y_s)+Df(Y_s)(Y_{s,t})+R_f,\qquad g(Y_t)=g(Y_s)+Dg(Y_s)(Y_{s,t})+R_g,\]
where $R_f, R_g$ are the corresponding second-order remainder. Whence, 
\begin{align*}
U_{s,t}=&\ f(Y_t)\otimes g(Y_t)-f(Y_s)\otimes g(Y_s)\\
=&\ (f(Y_s)+Df(Y_s)Y_{s,t}+R_f)\otimes (g(Y_s)+Dg(Y_s)Y_{s,t}+R_g)-f(Y_s)\otimes g(Y_s)\\
=&\ Df(Y_s)[Y_{s,t}]\otimes g(Y_s)
+
f(Y_s)\otimes Dg(Y_s)[Y_{s,t}]
+
R^U_{s,t},
\end{align*}
where \begin{align*}
 R^U_{s,t}
=&\ f(Y_s)\otimes R_g+Df(Y_s)Y_{s,t}\otimes R_g+Df(Y_s)Y_{s,t}\otimes Dg(Y_s)Y_{s,t}+R_f\otimes g(Y_s)\\
&\ +R_f\otimes Dg(Y_s)Y_{s,t}+R_f\otimes R_g.
\end{align*}
By $f,g \in \mathbf F_3$ and Lemma~\ref{prop:functional-calculus-input}, there are constants $C_1$ and $C_2$ such that 
\[\|Df(y)\|\le C_1\|f\|_{\mathbf F_1},\qquad \|Dg(y)\|\le C_1\|g\|_{\mathbf F_1},\] \[\|D^2 f(y)\|\le C_2\|f\|_{\mathbf F_2},\qquad \|D^2 g(y)\|\le C_2 \|g\|_{\mathbf F_2}.\]
Because $Df$ and $Dg$ are Lipschitz in $\E$, and $Y\in \mathcal C_1^\gamma ([0,T], \E)$, the Taylor reminder terms satisfy
\[\|R_f\|\lesssim \|f\|_{\mathbf F_2}\|Y_{s,t}\|^2 \lesssim \|f\|_{\mathbf F_2}\|Y\|_{\gamma;[0,T]}^2|t-s|^{2\gamma},\]
\[\|R_g\|\lesssim \|g\|_{\mathbf F_2}\|Y_{s,t}\|^2 \lesssim \|g\|_{\mathbf F_2}\|Y\|_{\gamma;[0,T]}^2|t-s|^{2\gamma}.\]
Thus
\begin{align}\label{eq:controlled-composition-remainder-bound}
 \norm{R^U_{s,t}}_{\A\widehat\otimes\A}
\le &\ \|f(Y_s)\otimes R_g\|+\|Df(Y_s)Y_{s,t}\otimes R_g\|+\| Df(Y_s)Y_{s,t}\otimes Dg(Y_s)Y_{s,t}\|+\|R_f\otimes g(Y_s)\|\nonumber\\
&\ +\|R_f\otimes Dg(Y_s)Y_{s,t}\|+\|R_f\otimes R_g\|\nonumber\\
\le &\ \|f(Y_s)\|\cdot \|R_g\|+\|R_f\|\cdot \|g(Y_s)\|+\|Df(Y_s)\|\cdot \|Y_{s,t}\|\cdot \|Dg(Y_s)\|\cdot \|Y_{s,t}\|+\|R_f\|\cdot \|R_g\|\nonumber\\
&\ +\|Df(Y_s)\|\cdot \|Y_{s,t}\|\cdot \|R_g\|+\|R_f\|\cdot \|Dg(Y_s)\|\cdot \|Y_{s,t}\|\hspace{1cm}(\text{by~\eqref{eq:projective-elementary-bound}})\nonumber\\
\le &\ C|t-s|^{2\gamma}(\|f\|_{\mathbf F_0} \|g\|_{\mathbf F_2} \|Y\|_{\gamma;[0,T]}^2+\|f\|_{\mathbf F_2}\|g\|_{\mathbf F_0}\|Y\|_{\gamma;[0,T]}^2+\|f\|_{\mathbf F_1}\|g\|_{\mathbf F_1}\|Y\|_{\gamma;[0,T]}^2\nonumber\\
&\ +T^\gamma \|f\|_{\mathbf F_1}\|g\|_{\mathbf F_2}\|Y\|_{\gamma;[0,T]}^3+T^\gamma\|f\|_{\mathbf F_2}\|g\|_{\mathbf F_1}\|Y\|_{\gamma;[0,T]}^3+T^{2\gamma}\|f\|_{\mathbf F_2}\|g\|_{\mathbf F_2}\|Y\|_{\gamma;[0,T]}^4)\nonumber\\   
\le &\ 
C_\Sigma
\left(
1+\norm{Y}_{\gamma;[0,T]}^2
\right)
\abs{t-s}^{2\gamma}.
\end{align}
where the constant $C_{\Sigma}$ is obtained by combining all constants $C$, interval-length factors, and the norms of $f$ and $g$. Substituting
\[
Y_{s,t}
=
Y_s^X\sharpact X_{s,t}+Y^\flat_{s,t}\]
into the two first-order terms and using the algebraic identities for the sharp actions gives
\begin{align*}
&\ D\Sigma_0(Y_s)[Y_s^X\sharpact X_{s,t}]\\
=&\ \sum_{l=1}^m\big((\partial f_l(Y_s)\sharpact (Y^X_s\sharpact X_{s,t}))\otimes g_l(Y_s)+f_l(Y_s)\otimes(\partial g_l(Y_s)\sharpact (Y^X_s\sharpact X_{s,t}))\big)\hspace{1cm}(\text{by~\eqref{eq:D-Sigma}})\\
=&\ 
X_{s,t}\sharpact U_s^{X,1}
+
U_s^{X,2}\sharpact X_{s,t},
\end{align*}
with~\eqref{eq:SigmaY-leading}. Next, we are going to prove $U\in\bcQ_X([0,T])$. 
    For $$U^\flat_{s,t}=Df(Y_s)Y^\flat_{s,t}\otimes g(Y_s)+f(Y_s)\otimes Dg(Y_s)Y^\flat_{s,t}+R^U_{s,t},$$
    by~\eqref{eq:controlled-composition-remainder-bound} and 
    \[\|Df(Y_s)Y^\flat_{s,t}\otimes g(Y_s)\|\lesssim \|f\|_{\mathbf F_1}\|g\|_{\mathbf F_0}\|Y^\flat\|_{2\gamma;[0,T]}|t-s|^{2\gamma},\]
    \[\|f(Y_s)\otimes Dg(Y_s)Y^\flat_{s,t}\|\lesssim \|f\|_{\mathbf F_0}\|g\|_{\mathbf F_1}\|Y^\flat\|_{2\gamma;[0,T]}|t-s|^{2\gamma},\]
we have
$U^\flat\in \mathcal C_2^{2\gamma}([0,T];\mathcal{A}\widehat{\otimes}\mathcal{A})$ and $$\|U^\flat\|_{2\gamma;[0,T]}\le C_\Sigma(1+\|Y\|_{\gamma;[0,T]}^2+\|Y^\flat\|_{2\gamma;[0,T]})\le C_\Sigma(1+\|Y\|_{\cQ_X([0,T])}^2).$$
On the other hand, since  
$Y\in\mathcal C_1^\gamma([0,T];\mathcal A)$
and the maps $f$, $g$, $\partial f$ and $\partial g$ are
Lipschitz continuous, we have
$$ f(Y),\,g(Y)\in\mathcal C_1^\gamma([0,T];\mathcal A), \qquad \partial f(Y),\,\partial g(Y)\in
\mathcal C_1^\gamma ([0,T];\mathcal A\widehat{\otimes}\mathcal A).$$
Since
$ Y^X\in\mathcal C_1^\gamma
    ([0,T];\mathcal A\widehat{\otimes}\mathcal A),$
the continuity of tensor multiplication with respect to the
projective tensor norm yields
\begin{align*}
U=&\ f(Y)\otimes g(Y)\in\mathcal C_1^\gamma ([0,T];\mathcal A\widehat{\otimes}\mathcal A),\\
U^{X,1}=&\ \partial f(Y)Y^X\otimes g(Y)\in \mathcal C_1^\gamma([0,T];\mathcal A^{\widehat{\otimes}3}),\\
U^{X,2}=&\ f(Y)\otimes \partial g(Y)Y^X\in \mathcal C_1^\gamma([0,T];\mathcal A^{\widehat{\otimes}3}).
\end{align*}
Therefore, $U\in\bcQ_X([0,T])$.  
  
\eqref{it-2}. The H\"older estimates for $U^{X,1}$ and $U^{X,2}$ follow from
Lemma~\ref{prop:functional-calculus-input}, the projective tensor inequality, and
\begin{equation}
\label{eq:Y-holder-from-controlled}
\norm{Y}_{\gamma;[0,T]}
\le
\left(
1+\norm{X}_{\gamma;[0,T]}
\right)
\norm{Y}_{\cQ_X([0,T])}.
\end{equation}
Whence, 
\begin{align*}
\|U\|_{\bcQ_X([0,T])}=&\ \|U\|+ \|U\|_{\gamma;[0,T]}+\|U^{X,1}\|+\|U^{X,2}\|+\|U^{X,1}\|_{\gamma;[0,T]}+\|U^{X,2}\|_{\gamma;[0,T]}+\|U^\flat\|_{2\gamma;[0,T]}\\
\le &\ C_{\Sigma}(1+\|Y\|_{\gamma;[0,T]}^2)\\
\le &\ C_{\Sigma}(1+\|Y\|_{\cQ_X([0,T])}^2)(1+\|\mathbf X\|_{\gamma;[0,T]}^2).\hspace{1cm}(\text{by~\eqref{eq:roughness-size} and ~\eqref{eq:Y-holder-from-controlled}})
\end{align*}
Following the proof of~\cite[Proposition~4.10]{DeyaSchott2013}, we expand each summand and add the resulting expansions. Taking adjoints exchanges the roles of the two first-order triprocesses and preserves the relevant norms. The asserted expansion and bounds for the symmetrized coefficient then follow by linearity and the triangle inequality.
\end{proof}

The next two propositions give the controlled expansions and norm estimates for the first and second coefficient variations.

\begin{proposition}
\label{prop:linearized-integrand-controlled}
Let \(\Sigma\) be a self-adjoint coefficient of order $4$ in the sense
of Definition~\ref{def:admissible-coefficient}, and let
$Y,J\in\cQ_X^{*}([0,T])$. Then
\begin{enumerate}
\item\label{Prop215-a}
The path $U^{Y,J}$ defined by $U^{Y,J}_t:=D\Sigma(Y_t)[J_t]$
is a self-adjoint controlled biprocess.

\item\label{Prop215-b}
For every $R\ge1$, whenever $\norm{Y}_{\cQ_X([0,T])}\le R$,
\begin{equation}
\label{eq:linearized-integrand-bound}
 \norm{U^{Y,J}}_{\bcQ_X([0,T])}
 \le C_{\Sigma,R}\bigl(1+\norm{\mathbf X}_{\gamma;[0,T]}^{4}\bigr)
       \norm{J}_{\cQ_X([0,T])}.
\end{equation}

\item\label{Prop215-c}
If $R\ge1$ and $Y_0,Y_1,J_0,J_1\in\cQ_X^{*}([0,T])$ all have norm
at most $R$, then
\begin{equation}
\label{eq:linearized-integrand-difference}
\begin{aligned}
 &\norm{D\Sigma(Y_1)[J_1]-D\Sigma(Y_0)[J_0]}_{\bcQ_X([0,T])}\\
 &\quad\le C_{\Sigma,R}\bigl(1+\norm{\mathbf X}_{\gamma;[0,T]}^{6}\bigr)
 \Bigl(\norm{J_1-J_0}_{\cQ_X([0,T])}\\
 &\hspace{6em}
 +\norm{Y_1-Y_0}_{\cQ_X([0,T])}\norm{J_0}_{\cQ_X([0,T])}\Bigr).
\end{aligned}
\end{equation}
\end{enumerate}
\end{proposition}

\begin{proof}
\smallskip
\noindent\textup{(\ref{Prop215-a})} 
For an elementary term $\Sigma(y)=f(y)\otimes g(y)$, ~\eqref{eq:D-Sigma} gives
\[
 D\Sigma(y)[h]
 =(\partial f(y)\sharpact h)\otimes g(y)
  +f(y)\otimes(\partial g(y)\sharpact h).
\]
For \(b\in\A\widehat\otimes\A\), set
\[
 B_1(y)[b]:=(\partial f(y)\cdot b)\otimes g(y),
 \qquad
 B_2(y)[b]:=f(y)\otimes(\partial g(y)\cdot b).
\]
For the full coefficient, take the same finite linear combination,
including the terms arising from symmetrization.
By~\eqref{eq:config-two-product} and~\eqref{eq:first-frechet-tensor}, for $x\in \E, b\in (\mathcal A \widehat{\otimes} \mathcal A)^*$,
\[
 D\Sigma(y)[b\sharpact x]
 =x\sharpact B_1(y)[b]+B_2(y)[b]\sharpact x.
\]
For a coefficient of order $r$, each $B_i$ is $C_b^{r-1}$ with
values in $\cL(\A\widehat\otimes\A,\A^{\widehat\otimes3})$.

Write $U=U^{Y,J}$. Taylor expansion in $Y$ and linearity in $J$
give
\[
 U_{s,t}
 =D^2\Sigma(Y_s)[Y_{s,t},J_s]+D\Sigma(Y_s)[J_{s,t}]+R_{s,t},
\]
where, by \eqref{eq:Sigma-Cr-bound},
\[
 \norm{R_{s,t}}
 \le C_\Sigma\bigl(
      \norm{J_s}\norm{Y_{s,t}}^2
     +\norm{Y_{s,t}}\norm{J_{s,t}}\bigr).
\]
Insert the controlled expansions of $Y_{s,t}$ and $J_{s,t}$.
Differentiating the identity for $D\Sigma(y)[b\sharpact x]$ in $y$,
with $b$ and $x$ fixed, yields
\[
 U_{s,t}
 =X_{s,t}\sharpact U_s^{X,1}
  +U_s^{X,2}\sharpact X_{s,t}+U^\flat_{s,t},
\]
with
\[
 \begin{aligned}
 U_s^{X,i}
 &=DB_i(Y_s)[J_s][Y_s^X]+B_i(Y_s)[J_s^X],
 \qquad i=1,2,\\
 U^\flat_{s,t}
 &=D^2\Sigma(Y_s)[Y^\flat_{s,t},J_s]
   +D\Sigma(Y_s)[J^\flat_{s,t}]+R_{s,t}.
 \end{aligned}
\]
The two leading triprocesses are $\gamma$-H\"older, since
$Y,J,Y^X,J^X$ are bounded and $\gamma$-H\"older and both $B_i$
and $DB_i$ are Lipschitz. The bound on $R_{s,t}$ gives
$\norm{U^\flat_{s,t}}\lesssim |t-s|^{2\gamma}$. 
Since $\Sigma$ is self-adjoint and $Y_t,J_t\in\E$, we have
\begin{equation}~\label{Self-DSig}
\begin{aligned}
 \bigl(D\Sigma(Y_t)[J_t]\bigr)^*
 &=\lim_{\varepsilon\to0}
 \frac{\Sigma(Y_t+\varepsilon J_t)^*-\Sigma(Y_t)^*}
      {\varepsilon}=D\Sigma(Y_t)[J_t].
\end{aligned}
\end{equation}
Thus $U^{Y,J}$ is self-adjoint. This proves~\textup{(\ref{Prop215-a})}.

\smallskip
\noindent\textup{(\ref{Prop215-b})} 
We give the estimate for the \(p\)-th variation, since
\(p=2\) will also be used in~\textup{(\ref{Prop215-c})}. 
The calculation and bounds below hold for general $r$ and
$1\le p\le r-2$. We apply them with $r=4$ and $p=1,2$
in the present proposition. 
For controlled directions \(H_1,\ldots,H_p\), set
\[
 \begin{aligned}
 Z:=&(Y,H_1,\ldots,H_p),\\
 F_p(y,h_1,\ldots,h_p):=&D^p\Sigma(y)[h_1,\ldots,h_p],
 \qquad W_p:=F_p(Z).
 \end{aligned}
\]
Differentiating $F_p$ gives one term from its base
variable and one from each direction. Applying the factorization
in~\textup{(\ref{Prop215-a})} to these terms gives the leading
triprocesses
\[
 \begin{aligned}
 W_p^{X,i}
 &=D^pB_i(Y)[H_1,\ldots,H_p][Y^X]\\
 &\quad+\sum_{j=1}^p
 D^{p-1}B_i(Y)[H_1,\ldots,\widehat{H_j},\ldots,H_p][H_j^X],
 \qquad i=1,2,
 \end{aligned}
\]
with all factors evaluated at the same time. The hat denotes omission
and \(D^0B_i=B_i\). With \(Z^\flat\) denoting the vector of input
remainders, Taylor's formula gives
\[
 \begin{aligned}
 W_{p;s,t}
 &=X_{s,t}\sharpact W_{p,s}^{X,1}
   +W_{p,s}^{X,2}\sharpact X_{s,t}+W^\flat_{p;s,t},\\
 W^\flat_{p;s,t}
 &=DF_p(Z_s)[Z^\flat_{s,t}] 
 +\sint_0^1(1-\vartheta)
    D^2F_p(Z_s+\vartheta Z_{s,t})[Z_{s,t},Z_{s,t}]\,\dd\vartheta .
 \end{aligned}
\]

Suppose \(\norm{Y}_{\cQ_X([0,T])}\le R\) and first normalize the directions
so that \(\norm{H_j}_{\cQ_X([0,T])}\le1\). On the set
\(\max_j\norm{h_j}\le1\), the maps \(F_p,DF_p,D^2F_p\) are uniformly
bounded by \eqref{eq:Sigma-Cr-bound}, since \(p+2\le r\). The segment
from \(Z_s\) to \(Z_t\) lies in this set. With the sum norm on the
product space,
\[
 \norm{Z_{s,t}}\le(R+p)|t-s|^\gamma,
 \qquad
 \norm{Z^\flat_{s,t}}\le(R+p)|t-s|^{2\gamma}.
\]
These bounds control \(\norm{W_p}\), \(\norm{W_p}_{\gamma;[0,T]}\)
and \(\norm{W_p^\flat}_{2\gamma;[0,T]}\) by \(C_{\Sigma,R,p}\).
To estimate \(W_p^{X,i}\), take the increment of one factor at a time.
Since \(p+1\le r-1\), the maps \(D^pB_i\) and \(D^{p-1}B_i\) are
bounded and Lipschitz. Their increments are bounded by
\(C_\Sigma\norm{Y_{s,t}}\). Each remaining increment is that of
\(H_j\), \(Y^X\), or \(H_j^X\) and has order \(|t-s|^\gamma\).
All the undifferenced factors are bounded. This gives the same bound
for \(\norm{W_p^{X,i}}+\norm{W_p^{X,i}}_{\gamma;[0,T]}\).
The path, its leading triprocesses and its remainder are multilinear
in the controlled directions. Rescaling therefore gives
\[
 \norm{W_p}+\norm{W_p}_{\bcQ_X([0,T])}
 \le C_{\Sigma,R,p}\prod_{j=1}^p\norm{H_j}_{\cQ_X([0,T])}.
\]
Taking \(p=1\) and \(H_1=J\) yields
\eqref{eq:linearized-integrand-bound}, since
\(1+\norm{\mathbf X}_{\gamma;[0,T]}^4\ge1\).

\noindent\textup{(\ref{Prop215-c})} 
Set 
$$\Delta Y:=Y_1-Y_0, \quad  \Delta J:=J_1-J_0,\quad 
Y_\vartheta:=Y_0+\vartheta\Delta Y.$$ Then
\(Y_\vartheta^X=Y_0^X+\vartheta\Delta Y^X\).
The fundamental theorem of calculus gives, pointwise in time,
\begin{equation}
\label{eq:D-Sigma-difference-ftc}
 D\Sigma(Y_1)-D\Sigma(Y_0)
 =\sint_0^1 D^2\Sigma(Y_\vartheta)[\Delta Y,\,\cdot\,]\,\dd\vartheta .
\end{equation}
Consequently,
 \begin{align*}
 D\Sigma(Y_1)[J_1]-D\Sigma(Y_0)[J_0]
 =D\Sigma(Y_1)[\Delta J]+\sint_0^1 D^2\Sigma(Y_\vartheta)[\Delta Y,J_0]\,\dd\vartheta .
 \end{align*}
This identity holds componentwise in the controlled expansions.
Indeed, differentiating
$$DB_i(Y_\vartheta)[J_0][Y_\vartheta^X]+B_i(Y_\vartheta)[J_0^X]$$
in \(\vartheta\) gives \(W_2^{X,i}\) from~\textup{(\ref{Prop215-b})}
with base \(Y_\vartheta\) and directions \(\Delta Y,J_0\).
Subtracting the two leading contractions from the path increments
then gives the identity for the remainders.

Since \(\norm{Y_\vartheta}_{\cQ_X([0,T])}\le R\), the estimate
in~\textup{(\ref{Prop215-b})} applies uniformly in \(\vartheta\).
Use \(p=1\) for the first term and \(p=2\) for the integrand
in the second term. Integrating the componentwise bounds gives
\[
 \norm{D\Sigma(Y_1)[J_1]-D\Sigma(Y_0)[J_0]}_{\bcQ_X([0,T])}
 \le C_{\Sigma,R}\bigl(
     \norm{\Delta J}_{\cQ_X([0,T])}
     +\norm{\Delta Y}_{\cQ_X([0,T])}\norm{J_0}_{\cQ_X([0,T])}\bigr).
\]
This proves \eqref{eq:linearized-integrand-difference}, since
\(1+\norm{\mathbf X}_{\gamma;[0,T]}^6\ge1\).
\end{proof}

The nonlinear derivative estimate below is the exact input needed for the invariant manifold remainder.

\begin{proposition}
\label{prop:second-variation-integrand}
Let \(\Sigma\) be a self-adjoint coefficient of order $5$.
\begin{enumerate}
\item~\label{it:1-prop:second-variation-integrand}  If $Y,J,K\in\cQ_X^{*}([0,T])$, then $D^2\Sigma(Y)[J,K]$ is a self-adjoint controlled biprocess. 
\item~\label{it:2-prop:second-variation-integrand} If $\norm{Y}_{\cQ_X([0,T])}\le R$ with $R\ge1$, then
\begin{equation}
\label{eq:second-variation-integrand-bound}
 \norm{D^2\Sigma(Y)[J,K]}_{\bcQ_X([0,T])}
 \le C_{\Sigma,R}\bigl(1+\norm{\mathbf X}_{\gamma;[0,T]}^{8}\bigr)
       \norm{J}_{\cQ_X([0,T])} \norm{K}_{\cQ_X([0,T])} .
\end{equation}
\item~\label{it:3-prop:second-variation-integrand} The map
\[ D^2\Sigma :
 \cQ_X([0,T])\times \cQ_X([0,T]) \times \cQ_X([0,T])\longrightarrow\bcQ_X([0,T]),\qquad
 (Y,J,K)\longmapsto D^2\Sigma(Y)[J,K],
\]
is locally Lipschitz for the corresponding controlled norms. 
\end{enumerate}
\end{proposition}

\begin{proof}
\eqref{it:1-prop:second-variation-integrand}. 
Use \(p=2\) and \((H_1,H_2)=(J,K)\) in the expansion proved in
Proposition~\ref{prop:linearized-integrand-controlled}. Its path component
is the symmetrization of \eqref{eq:D2-Sigma}. For
\(U=D^2\Sigma(Y)[J,K]\), its two triprocesses are
\[
 U^{X,i}
 =D^2B_i(Y)[J,K][Y^X]+DB_i(Y)[K][J^X]+DB_i(Y)[J][K^X],
 \qquad i=1,2.
\]
The remainder formula there with \(Z=(Y,J,K)\) gives a
\(2\gamma\)-H\"older remainder. Hence, $D^2\Sigma(Y)[J,K]$ is a controlled biprocess. For every
$\varepsilon\in\mathbb R$, we have 
\begin{align*}
 &\bigl(D^2\Sigma(Y_t)[J_t,K_t]\bigr)^*\\
 =&\ \lim_{\varepsilon\to0}
 \frac{\bigl(D\Sigma(Y_t+\varepsilon K_t)[J_t]\bigr)^*
       -\bigl(D\Sigma(Y_t)[J_t]\bigr)^*}
      {\varepsilon}\\
 =&\ \lim_{\varepsilon\to0}
 \frac{D\Sigma(Y_t+\varepsilon K_t)[J_t]
       -D\Sigma(Y_t)[J_t]}
      {\varepsilon}\hspace{1cm}(\text{by~\eqref{Self-DSig}})\\
 =&\ D^2\Sigma(Y_t)[J_t,K_t].
\end{align*}
This proves~\eqref{it:1-prop:second-variation-integrand}.

\eqref{it:2-prop:second-variation-integrand}. 
By the proof of Proposition~\ref{prop:linearized-integrand-controlled}, the bound for \(p=2\) gives
\eqref{eq:second-variation-integrand-bound}, since
\(1+\norm{\mathbf X}_{\gamma;[0,T]}^{8}\ge1\).

\eqref{it:3-prop:second-variation-integrand}. 
For two triples write $\Delta Y:=Y_1-Y_0$, $\Delta J:=J_1-J_0$, $\Delta K:=K_1-K_0$, and $Y_\vartheta:=Y_0+\vartheta\Delta Y$. 
Bilinearity in the last two arguments and the fundamental theorem of
calculus in the first give
\begin{align*}
&\ D^2\Sigma(Y_1)[J_1,K_1]-D^2\Sigma(Y_0)[J_0,K_0]\\
=&\ D^2\Sigma(Y_1)[\Delta J,K_1]+D^2\Sigma(Y_1)[J_0,\Delta K]+\sint_0^1
       D^3\Sigma(Y_\vartheta)[\Delta Y,J_0,K_0]\,\dd\vartheta.
\end{align*}
For the integral term, differentiating the displayed formula for
\(U^{X,i}\) along \(Y_\vartheta\) gives the formula for \(W_3^{X,i}\)
with directions \(\Delta Y,J_0,K_0\). Then the remainders agree by
the controlled expansion, as in \eqref{eq:D-Sigma-difference-ftc}.
Apply the bound for \(p=2\) to the first two terms and the bound for
\(p=3\) to the integrand. The latter uses derivatives of \(\Sigma\)
through order \(5\) and of \(B_i\) through order \(4\), both supplied
by the stated hypothesis. On a ball of radius \(R\) in the full input
norm, the full target norm of the difference is at most
\[
 \begin{aligned}
 C_{\Sigma,R}\Bigl(
 &\norm{\Delta J}_{\cQ_X([0,T])}\norm{K_1}_{\cQ_X([0,T])}
 +\norm{J_0}_{\cQ_X([0,T])} \norm{\Delta K}_{\cQ_X([0,T])}\\
 &+\norm{\Delta Y}_{\cQ_X([0,T])}
       \norm{J_0}_{\cQ_X([0,T])}\norm{K_0}_{\cQ_X([0,T])}
 \Bigr).
 \end{aligned}
\]
Since the undifferenced inputs have full norm at most \(R\), this is a
Lipschitz bound for the Cartesian product of the three input spaces.
\end{proof}

\begin{remark}
The conclusions of Propositions~\ref{prop:coefficient-frechet-bounds}-\ref{prop:second-variation-integrand} remain valid when $\Sigma(Y)=\sum_{i=1}^m f_i(Y)\otimes g_i(Y)$, where $g_i=f_i^*$ or $f_{m-i+1}^*$. The coefficients $f_i$ and $g_i$ in our main equation~\eqref{NC-diff-eq} are exactly those given by this choice.
\end{remark}

\section{Non-commutative rough differential equations}\label{sec:ncrde}
In this section, using the estimates from the Section~\ref{sec:preli}, we study pathwise
well-posedness and differentiability with respect to the initial
value, and construct the inverse solution maps by time reversal.

\subsection{Non-commutative rough differential equations}\label{sec:wellposedness}
The main purpose of this subsection is to formulate the equation using the controlled rough integral,
recall global existence and uniqueness, and prove a Lipschitz
estimate for the dependence of solutions on their initial values.
Let us first expose the non-commutative rough differential equation
\begin{equation}~\label{eq:main-nc-rde}
dY_t=\sum_{i=1}^m f_i(Y_t)\cdot d\mathbf X_t \cdot g_i(Y_t),\qquad
Y_0\in\E,
\end{equation}
which is a rough path lift of the non-commutative rough differential equation~\eqref{NC-diff-eq}. Here the coefficients $f_i, g_i$ and the path $Y$ are as in~\eqref{NC-diff-eq}, and the driving rough path $\mathbf X=(X,\mathbb X)$ is a lift of the driving signal $X$ in~\eqref{NC-diff-eq}.

\begin{definition}
The self-adjoint controlled process $(Y,Y^X)$ is called the {\bf solution to~\eqref{eq:main-nc-rde}} if
\begin{align}~\label{integ-eq-nc-rde}
Y_t=&\ Y_0+\sum_{i=1}^m\cJ_{0,t}^{\mathbf X}\left(f_i(Y)\cdot d\mathbf X\cdot g_i(Y)\right)=Y_0+\cJ_{0,t}^{\mathbf X}(\Sigma(Y)\sharpact d\mathbf X), \\
Y^X=&\ \Sigma(Y):=\sum_{i=1}^mf_i(Y)\otimes g_i(Y).\nonumber
\end{align}
In particular, we also call $Y:[0,T]\to \E$ a solution to~\eqref{NC-diff-eq} if
$(Y,Y^X)$ is the solution to~\eqref{eq:main-nc-rde}.
\end{definition}

By~\cite[Theorem~4.15]{DeyaSchott2013}, there are the existence and uniqueness of the solution to~\eqref{eq:main-nc-rde} as follows.

\begin{lemma}~\cite[Theorem~4.15]{DeyaSchott2013}~\label{prop:global-wellposedness}   
For a self-adjoint coefficient of order $3$, ~\eqref{eq:main-nc-rde} admits a unique solution $\left(Y,Y^X=\Sigma(Y)\right)\in \cQ_X^{*}([0,T])$ such that 
$$Y_t^*=Y_t,\qquad (Y_t^X)^*=Y_t^X,\qquad \forall t\in [0,T],$$ and 
\begin{align}~\label{eq:global-solution-bound}
\|(Y,Y^X)\|_{\cQ_X([0,T])}\le Q_T(\|Y_0\|, \|\mathbf X\|_{\gamma;[0,T]}),
\end{align}
for some polynomial expression $Q_T$ depending only on $T$. 
\end{lemma}

The following proposition describes the Lipschitz continuity of the solution to~\eqref{eq:main-nc-rde} with respect to different initial values.

\begin{proposition}
\label{prop:initial-lipschitz}
For a coefficient of order $3$, let $\mathbf Y^{a_i}:=\left(Y^{a_i},\Sigma(Y^{a_i})\right)$ be the solution to~\eqref{eq:main-nc-rde} with $Y_0=a_i\in \E$, $i=0,1$. For every $T,R>0$, there is a deterministic polynomial $Q_{T,R}$ such that
\begin{align*} 
\norm{\mathbf Y^{a_1}-\mathbf Y^{a_0}}_{\cQ_X([0,T])}
\le
\norm{a_1-a_0}
\exp
\left(
Q_{T,R}(\|\mathbf X\|_{\gamma;[0,T]})
\right)
\end{align*}
whenever $\norm{a_0},\norm{a_1}\le R$.
\end{proposition}

\begin{proof}
On one mesh interval $I=[t_j,t_{j+1}]$, subtracting the two equations gives
\[
Y_t^{a_1}-Y_t^{a_0}
=
Y_{t_j}^{a_1}-Y_{t_j}^{a_0}+
\cJ_{t_j,t}^{\mathbf X}
\left(
[\Sigma(Y^{a_1})-\Sigma(Y^{a_0})]\sharpact\dd \mathbf X
\right).\]
The controlled composition estimate, the integral estimate, and boundedness of $D\Sigma$ yield
\begin{align*} 
\norm{\mathbf Y^{a_1}-\mathbf Y^{a_0}}_{\cQ_X(I)}
\le
Q_I\norm{Y_{t_j}^{a_1}-Y_{t_j}^{a_0}}
+
\frac12
\norm{\mathbf Y^{a_1}-\mathbf Y^{a_0}}_{\cQ_X(I)}.
\end{align*}
The factor $1/2$ is obtained from the mesh smallness condition. Absorbing it gives
\begin{equation}
\label{eq:local-difference-absorbed}
\norm{\mathbf Y^{a_1}-\mathbf Y^{a_0}}_{\cQ_X(I)}
\le
2Q_I\norm{Y_{t_j}^{a_1}-Y_{t_j}^{a_0}},
\end{equation}
where $Q_I$ is polynomial in $\|\mathbf X\|_{\gamma;[0,T]}$ and in the solution bound from
Lemma~\ref{prop:global-wellposedness}.  Evaluating at $t_{j+1}$ and iterating over several 
intervals gives
\[
\norm{Y_{t_j}^{a_1}-Y_{t_j}^{a_0}}
\le
(2Q_I)^j\norm{a_1-a_0}.
\]
In fact, 
\begin{align*}
\|Y_{t_{j+1}}^{a_1}-Y_{t_{j+1}}^{a_0}\|\le &\ \|\mathbf Y^{a_1}-\mathbf Y^{a_0}\|_{\cQ_X(I)}\hspace{1cm}(\text{by~\eqref{eq:controlled-norm}})\\
\le &\ 2Q_I\|Y_{t_j}^{a_1}-Y_{t_j}^{a_0}\|.\hspace{1cm}(\text{by~\eqref{eq:local-difference-absorbed}})
\end{align*}
Then by $\|Y_{t_0}^{a_1}-Y_{t_0}^{a_0}\|=\|a_1-a_0\|$, one has
\[\|Y_{t_j}^{a_1}-Y_{t_j}^{a_0}\|\le 2Q_I\|Y_{t_{j-1}}^{a_1}-Y_{t_{j-1}}^{a_0}\|\le \cdots \le (2Q_I)^j\|a_1-a_0\|.\]
Thus, $$\norm{\mathbf Y^{a_1}-\mathbf Y^{a_0}}_{\cQ_X([0,T])}
\le
\norm{a_1-a_0}
\exp
\left(
Q_{T,R}(\|\mathbf X\|_{\gamma;[0,T]})
\right).$$
This completes the proof.
\end{proof}

\subsection{Initial-value differentiability and quantitative derivative estimates}
\label{sec:differentiability}
In this subsection, we present several derivative estimates required to prove the results related to invariant manifolds.

Let $\mathbf Y^a=(Y^a,\Sigma(Y^a))$ be the unique solution
of~\eqref{eq:main-nc-rde} with initial value $a\in\E$, where $Y^a$
solves~\eqref{NC-diff-eq}. For $h\in\E$, consider the first variational
equation
\begin{equation}\label{eq:first-variational-equation}
 J_t^{a,h}
 =h+\cJ_{0,t}^{\mathbf X}
 \bigl(D\Sigma(Y^a)[J^{a,h}]\sharpact\dd\mathbf X\bigr).
\end{equation}
Here, a solution to~\eqref{eq:first-variational-equation} is a self-adjoint controlled process
$\mathbf J^{a,h}=(J^{a,h},(J^{a,h})^X)$ with
$(J^{a,h})^X=D\Sigma(Y^a)[J^{a,h}]$. By Proposition~\ref{prop:linearized-integrand-controlled},
the integrand $D\Sigma(Y^a)[J^{a,h}]$ is a self-adjoint
controlled biprocess.

We next establish uniqueness and obtain estimates for solutions to~\eqref{eq:first-variational-equation}. 

\begin{proposition}\label{prop:first-variation-wellposed}
Suppose that $\Sigma$ is a self-adjoint coefficient of order $4$
and that the hypotheses of Proposition~\ref{prop:global-wellposedness}
hold.
\begin{enumerate}
\item\label{it-01}
For every $T>0$ and $a,h\in\E$,
equation~\eqref{eq:first-variational-equation} admits a unique solution on $[0,T]$.
\item\label{it-02}
For every $T>0$, there exists a deterministic polynomial
$\widetilde Q_T$ in two variables with nonnegative coefficients
such that, for all $a,h\in\E$,
\begin{equation}\label{eq:first-variation-bound}
 \|\mathbf J^{a,h}\|_{\cQ_X([0,T])}
 \le \|h\|\exp\left(
 \widetilde Q_T\bigl(\|a\|,\|\mathbf X\|_{\gamma;[0,T]}\bigr)\right).
\end{equation}
\end{enumerate}
\end{proposition}

\begin{proof}
\textup{(\ref{it-01})}
Fix $T>0$ and $a,h\in\E$. Write $\mathbf Y:=(Y,Y^X):=\mathbf Y^a$
and abbreviate $(J,J^X)$ to $J$. By Proposition~\ref{prop:global-wellposedness}, applied on the ball
of radius $1+\|a\|$, we choose a deterministic polynomial $P_T$
in two variables with nonnegative coefficients such that
\begin{equation}\label{eq:first-var-base-bound}
 \|\mathbf Y\|_{\cQ_X([0,T])}\le R':=1+P_T(\|a\|,\|\mathbf X\|_{\gamma;[0,T]}).
\end{equation}
For $I=[u,v]\subseteq[0,T]$ and $J\in\cQ_X^{*}(I)$, set
$U(J):=D\Sigma(Y)[J]$. By the proof of
Proposition~\ref{prop:linearized-integrand-controlled}, $U(J)$ is a self-adjoint controlled biprocess, where
\begin{equation}\label{eq:first-var-leading}
 \begin{aligned}
 U(J)_s^{X,i}&=DB_i(Y_s)[J_s][Y_s^X]+B_i(Y_s)[J_s^X],
 \qquad i=1,2 .
 \end{aligned}
\end{equation}
The product and Taylor estimates give
\[
 \begin{aligned}
 \|U(J)\|+\|U(J)\|_{\gamma;I}
 &\le C_\Sigma(1+R')\|J\|_{\mathcal Q_X(I)},\\
 \|U(J)^{X,i}\|+\|U(J)^{X,i}\|_{\gamma;I}
 &\le C_\Sigma(1+R')^2\|J\|_{\mathcal Q_X(I)},\\
 \|U(J)^\flat\|_{2\gamma;I}
 &\le C_\Sigma\bigl(1+2R'+(R')^2\bigr)\|J\|_{\mathcal Q_X(I)}.
 \end{aligned}
\]
Thus, uniformly in $I$,
\begin{equation}\label{tag2}
 \|U(J)\|_{\bcQ_X(I)}\le K\|J\|_{\cQ_X(I)},\qquad
 K:=C_\Sigma(1+R')^2(1+\|\mathbf X\|_{\gamma;[0,T]}^4).
\end{equation}

For $\ell=|I|\le1$ and $U\in\bcQ_X(I)$, let
$Z_t=\cJ_{u,t}^{\mathbf X}(U\sharpact\dd\mathbf X)$, $Z^X=U$.
By the controlled expansion and the sewing estimate in Lemma~\ref{thm:deya-integral}, for some integer $m_0\ge1$,
\[
 \begin{aligned}
 \|U^{X,i}\|
 &\le\|U_u^{X,i}\|_{\mathcal A\widehat{\otimes}\mathcal A\widehat{\otimes}\mathcal A}+\ell^\gamma[U^{X,i}]_{\gamma;I},\\
 \|U\|_{\gamma;I}
 &\le \|\mathbf X\|_{\gamma;[0,T]}\sum_{i=1}^2\|U^{X,i}\|
     +\ell^\gamma[U^\flat]_{2\gamma;I},\\
 \|Z^\flat\|_{2\gamma;I}
 &\le C_\gamma(1+\|\mathbf X\|_{\gamma;[0,T]}^{m_0})\Bigl(
 \sum_{i=1}^2\|U^{X,i}\|
 +\ell^\gamma\|U\|_{\bcQ_X(I)}\Bigr),\\
 \|Z\|_{\gamma;I}
 &\le \|\mathbf X\|_{\gamma;[0,T]}\bigl(\|U_u\|+\ell^\gamma\|U\|_{\gamma;I}\bigr)
      +\ell^\gamma\|Z^\flat\|_{2\gamma;I}.
 \end{aligned}
\]
Since $Z_u=0$, for some $A=C_\gamma(1+\|\mathbf X\|_{\gamma;[0,T]}^m)\ge1$, $m\in\mathbb N$,
\begin{equation}\label{tag3}
 \|(Z,U)\|_{\cQ_X(I)}
 \le A\Bigl(\|U_u\|+\sum_{i=1}^2\|U_u^{X,i}\|
                +\ell^\gamma\|U\|_{\bcQ_X(I)}\Bigr).
\end{equation}
In particular,
\begin{equation}\label{tag4}
 U_u=U_u^{X,1}=U_u^{X,2}=0
 \quad\Longrightarrow\quad
 \|(Z,U)\|_{\cQ_X(I)}\le A\ell^\gamma\|U\|_{\bcQ_X(I)} .
\end{equation}
Choose
\begin{equation}\label{tag5}
 \delta:=\min\{1,T,(2A(1+K))^{-1/\gamma}\},
 \qquad AK\delta^\gamma\le\tfrac12.
\end{equation}
For $|I|\le\delta$ and $b\in\E$, set
\[
 \begin{aligned}
 B&:=D\Sigma(Y_u)[b],\\
 \cQ_X^{u,b}(I)&:=\{(J,J^X)\in\cQ_X^{*}(I):J_u=b,\ J_u^X=B\},\\
 \Phi_{I,b}(J)&:=
 \left(b+\cJ_{u,\Bcdot}^{\mathbf X}
          (U(J)\sharpact\dd\mathbf X),\,U(J)\right).
 \end{aligned}
\]
The subspace $\cQ_X^{u,b}(I)$ is closed and contains
$(b+B\sharpact X_{u,\Bcdot},B)$. Self-adjointness follows by continuity
of rough integration and the controlled biprocess limit
\[
 \frac{\Sigma(\mathbf Y+\varepsilon J)-\Sigma(\mathbf Y)}{\varepsilon}
 =\sint_0^1 D\Sigma(\mathbf Y+\theta\varepsilon J)[J]\,\dd\theta
 \xrightarrow[]{\bcQ_X(I)} U(J),\qquad \text{ as }\varepsilon\to0,
\]
by Proposition~\ref{prop:linearized-integrand-controlled}.
Since $U(J)_u=B$ for $J\in\cQ_X^{u,b}(I)$, we have $\Phi_{I,b}(\cQ_X^{u,b}(I))\subseteq\cQ_X^{u,b}(I)$. 

For any $J,\widetilde J\in\cQ_X^{u,b}(I)$, 
 \begin{align*}
 \|\Phi_{I,b}(J)-\Phi_{I,b}(\widetilde J)\|_{\cQ_X(I)}
 \le &\ A|I|^\gamma\|U(J-\widetilde J)\|_{\bcQ_X(I)}\hspace{1cm}(\text{by~\eqref{tag4}})\\
 \le &\  AK\delta^\gamma\|J-\widetilde J\|_{\cQ_X(I)}\hspace{1.5cm}(\text{by~\eqref{tag2}})\\
 \le &\ \tfrac12\|J-\widetilde J\|_{\cQ_X(I)}\hspace{2.2cm}(\text{by~\eqref{tag5}}).
 \end{align*}
The Banach fixed point theorem gives a unique local solution,
since every solution with $J_u=b$ satisfies $J_u^X=B$.

Set $$N:=\lceil \frac{T}{\delta}\rceil, \qquad t_j:=\frac{jT}{N},\qquad I_j:=[t_j,t_{j+1}],\qquad  0\le j<N.$$
Starting from $J_0=h$, we solve successively on each $I_j$.
Since both $J$ and its Gubinelli derivative
$J^X=D\Sigma(Y)[J]$ agree at the common endpoints, the concatenation argument for controlled paths yields
\begin{equation}\label{eq:first-var-gluing}
\|J\|_{\cQ_X([0,T])}
\le C(1+M)N^2
\max_{0\le j<N}\|J\|_{\cQ_X(I_j)}.
\end{equation}
Global existence and uniqueness now follow from the additivity
of the rough integral and local uniqueness.

\medskip
\noindent\textup{(\ref{it-02})}
On $I=[u,v]$, write $U=U(J)$. By~\eqref{tag2} and~\eqref{tag3},
\begin{equation}\label{tag8}
 \|J\|_{\cQ_X(I)}
 \le \|J_u\|+A\Bigl(\|U_u\|+\sum_{i=1}^2\|U_u^{X,i}\|
                +\delta^\gamma K\|J\|_{\cQ_X(I)}\Bigr).
\end{equation}
Since $Y_u^X=\Sigma(Y_u)$ and $J_u^X=D\Sigma(Y_u)[J_u]$,
\eqref{eq:first-var-leading} gives
\[
 U_u^{X,i}=DB_i(Y_u)[J_u][\Sigma(Y_u)]
             +B_i(Y_u)(D\Sigma(Y_u)[J_u]) .
\]
Thus, by the uniform bounds on $\Sigma,D\Sigma,B_i,DB_i$,
\begin{equation}\label{tag9}
 \|U_u\|+\sum_{i=1}^2\|U_u^{X,i}\|\le C_\Sigma\|J_u\|,
\end{equation}
Combining~\eqref{tag8}, \eqref{tag9} and~\eqref{tag5}, we obtain
\begin{align}
 \|J\|_{\cQ_X(I)}
 &\le\frac{1+AC_\Sigma}{1-AK\delta^\gamma}\|J_u\|
 \le C_*\|J_u\|,\qquad C_*:=2(1+AC_\Sigma),\label{tag10}\\
 \|J_{t_{j+1}}\|&\le\|J\|_{\cQ_X(I_j)}
 \le C_*\|J_{t_j}\|.\nonumber
\end{align}
Iterating from $J_0=h$ yields
\begin{align*}
 \|J_{t_j}\|\le C_*^j\|h\|,\qquad
 L\le\max_{0\le j<N} C_*^{j+1}\|h\|=C_*^N\|h\|.
\end{align*}
By~\eqref{eq:first-var-gluing},
\begin{equation}\label{tag14}
 \|J\|_{\cQ_X([0,T])}\le C(1+\|\mathbf X\|_{\gamma;[0,T]})N^2 C_*^N\|h\|.
\end{equation}
In view of~\eqref{eq:first-var-base-bound}, \eqref{tag2},
\eqref{tag3} and~\eqref{tag10},
\[
 \begin{aligned}
 A&=C_\gamma(1+\|\mathbf X\|_{\gamma;[0,T]}^m),\qquad C_*=2(1+C_0 A),\\
 K&=C_\Sigma\bigl(2+P_T(\|a\|,\|\mathbf X\|_{\gamma;[0,T]})\bigr)^2(1+\|\mathbf X\|_{\gamma;[0,T]}^4).
 \end{aligned}
\]
Thus $A$ and $C_*$ are polynomials in $\|\mathbf X\|_{\gamma;[0,T]}$, and $K$ is a polynomial
in $(\|a\|,\|\mathbf X\|_{\gamma;[0,T]})$. Since $2A(1+K)\ge1$, setting $q=\lceil\frac{1}{\gamma}\rceil$
in the estimate from~\eqref{tag5} gives
\[
 \begin{aligned}
 N&\le1+\frac{T}{\delta}
 \le 2+T+T\bigl(2A(1+K)\bigr)^{\frac{1}{\gamma}}\\
 &\le 2+T+T\bigl(2A(1+K)\bigr)^q=:N_T(\|a\|,\|\mathbf X\|_{\gamma;[0,T]}).
 \end{aligned}
\]
Taking $C\ge1$ in~\eqref{tag14}, we obtain
\begin{equation}\label{tag15}
 \begin{aligned}
 \log\bigl(C(1+\|\mathbf X\|_{\gamma;[0,T]})N^2 C_*^N\bigr)
 &\le \log C+\|\mathbf X\|_{\gamma;[0,T]}+2N+NC_*\\
 &\le \log C+\|\mathbf X\|_{\gamma;[0,T]}+(2+C_*)N_T(\|a\|,\|\mathbf X\|_{\gamma;[0,T]})\\
 &=:\widetilde Q_T(\|a\|,\|\mathbf X\|_{\gamma;[0,T]}).
 \end{aligned}
\end{equation}
All coefficients of $\widetilde Q_T$ are nonnegative and independent
of $a,h$ and $\mathbf X$. Hence~\eqref{tag14} and~\eqref{tag15} yield
\[
 \|\mathbf J^{a,h}\|_{\cQ_X([0,T])}
 \le\|h\|\exp\left(
 \widetilde Q_T\bigl(\|a\|,\|\mathbf X\|_{\gamma;[0,T]}\bigr)\right).\qedhere
\]
\end{proof}

We next study the differentiability of the solution map for~\eqref{NC-diff-eq}.

\begin{proposition}\label{thm:first-differentiability}
Under the assumptions of Proposition~\ref{prop:first-variation-wellposed},
for every $t\ge0$, the solution map of~\eqref{NC-diff-eq},
\[
 \phi_t:\E\longrightarrow\E,\qquad a\longmapsto Y_t^a,
\]
is Fr\'echet differentiable on $\E$. Moreover, for every $a,h\in\E$,
\begin{equation}\label{eq:derivative-is-J}
 D\phi_t(a)[h]=J_t^{a,h},
\end{equation}
where $\mathbf J^{a,h}=(J^{a,h},D\Sigma(Y^a)[J^{a,h}])$
is the unique solution of~\eqref{eq:first-variational-equation}.
\end{proposition}

\begin{proof}
Fix $T>0$ and $a\in\E$.
Throughout the proof, $C$ denotes a positive constant which may
vary from line to line but is independent of $h$ with $\|h\|\le1$. First, by linearity of~\eqref{eq:first-variational-equation},
uniqueness and~\eqref{eq:first-variation-bound}, we know that $h\mapsto\mathbf J^{a,h}$ is a bounded
linear map from $\E$ to $\cQ_X^{*}([0,T])$. 

Next, we establish a stability estimate for the inhomogeneous
linear equation~\eqref{eq:first-diff-aux}. For $\|h\|\le1$, set
\[
 \Delta\mathbf Y:=\mathbf Y^{a+h}-\mathbf Y^a,\qquad
 \mathbf Y_\theta:=\mathbf Y^a+\theta\Delta\mathbf Y,
 \qquad 0\le\theta\le1.
\]
By Proposition~\ref{prop:global-wellposedness},
\[
 \sup_{0\le\theta\le1}
 \|\mathbf Y_\theta\|_{\cQ_X([0,T])}
 \le\sup_{\|b\|\le\|a\|+1}
 \|\mathbf Y^b\|_{\cQ_X([0,T])}\le C.
\]
For $\mathbf Z\in\cQ_X([0,T])$, define the linear operators
$$
 L_\theta:\cQ_X^*([0,T])\longrightarrow\bcQ_X([0,T]), \qquad 
 \mathbf Z \longmapsto D\Sigma(\mathbf Y_\theta)[\mathbf Z],$$
$$
 \overline L:\cQ_X^*([0,T])\longrightarrow\bcQ_X([0,T]), \qquad 
 \mathbf Z\longmapsto \sint_0^1L_\theta\mathbf Z\,\dd\theta.$$
By Proposition~\ref{prop:linearized-integrand-controlled}
and the boundedness of $D\Sigma$ and $D^2\Sigma$,
\begin{equation}\label{eq:first-diff-operators}
 \begin{aligned}
 \|L_\theta\mathbf Z\|_{\bcQ_X(I)}
 &\le C\|\mathbf Z\|_{\cQ_X(I)},\\
 \|(L_\theta-L_0)\mathbf Z\|_{\bcQ_X(I)}
 &\le C\theta\|\Delta\mathbf Y\|_{\cQ_X(I)}
              \|\mathbf Z\|_{\cQ_X(I)},
 \end{aligned}
\end{equation}
uniformly in $\theta$, $I$ and $h$. For $L\in\{L_0,\overline L\}$ and $F\in\bcQ_X([0,T])$, suppose that
\begin{equation}\label{eq:first-diff-aux}
 Z_t=z+\cJ_{0,t}^{\mathbf X}(U\sharpact\dd\mathbf X),
 \qquad Z^X=U=L\mathbf Z+F.
\end{equation}
By~\eqref{eq:first-var-leading} and~\eqref{eq:first-diff-operators},
for $I=[u,v]\subseteq[0,T]$ with $|I|\le1$,
\[
\begin{aligned}
 \|U\|_{\bcQ_X(I)}
 &\le C\|\mathbf Z\|_{\cQ_X(I)}+\|F\|_{\bcQ_X([0,T])},\\
 \|U_u\|+\sum_{i=1}^2\|U_u^{X,i}\|
 &\le C\bigl(\|Z_u\|+\|F\|_{\bcQ_X([0,T])}\bigr).
\end{aligned}
\]
Hence, by~\eqref{tag3},
\[
 \|\mathbf Z\|_{\cQ_X(I)}
 \le C_0\bigl(\|Z_u\|+\|F\|_{\bcQ_X([0,T])}\bigr)
 +C_1|I|^\gamma\|\mathbf Z\|_{\cQ_X(I)}.
\]
Choosing $\delta\in(0,1]$ such that
$C_1\delta^\gamma\le1/2$, we obtain, for $|I|\le\delta$,
\[
 \|\mathbf Z\|_{\cQ_X(I)}
 \le 2C_0\bigl(\|Z_u\|+\|F\|_{\bcQ_X([0,T])}\bigr).
\]
Iterating this estimate and applying the concatenation
estimate~\eqref{eq:first-var-gluing}, we obtain
\begin{equation}\label{eq:first-diff-stability}
 \|\mathbf Z\|_{\cQ_X([0,T])}
 \le C\bigl(\|z\|+\|F\|_{\bcQ_X([0,T])}\bigr).
\end{equation}

Now, we establish the local Lipschitz continuity of the
solution with respect to the initial value. Applying the fundamental theorem of calculus componentwise
and using~\eqref{eq:first-var-leading}, we obtain
\begin{align*}
 \Sigma(\mathbf Y^{a+h})-\Sigma(\mathbf Y^a)
 =\overline L\Delta\mathbf Y
 \quad\text{in }\bcQ_X([0,T]).
\end{align*}
Thus,
\[
 \Delta Y_t
 =h+\cJ_{0,t}^{\mathbf X}
 \bigl(\overline L\Delta\mathbf Y\sharpact\dd\mathbf X\bigr),
 \qquad
 \Delta Y^X=\overline L\Delta\mathbf Y.
\]
Applying~\eqref{eq:first-diff-stability} with
$(z,L,F)=(h,\overline L,0)$ yields
\begin{equation}\label{eq:first-diff-lipschitz}
 \|\Delta\mathbf Y\|_{\cQ_X([0,T])}\le C\|h\|.
\end{equation}

Finally, it remains to establish the quadratic remainder estimate
for $\mathbf R:=\Delta\mathbf Y-\mathbf J^{a,h}$. Subtracting~\eqref{eq:first-variational-equation} gives
\[
\begin{aligned}
 R_t
 &=\cJ_{0,t}^{\mathbf X}
 \bigl((L_0\mathbf R+F)\sharpact\dd\mathbf X\bigr),
 \qquad R^X=L_0\mathbf R+F,\\
 F&:=(\overline L-L_0)\Delta\mathbf Y
 =\sint_0^1(L_\theta-L_0)\Delta\mathbf Y\,\dd\theta,
\end{aligned}
\]
and 
\begin{equation}\label{eq:first-diff-remainder}
\begin{aligned}
 \|\mathbf R\|_{\cQ_X([0,T])}
 &\ \le C\|F\|_{\bcQ_X([0,T])}\hspace{1cm} (\text{by~\eqref{eq:first-diff-stability}})\\
 &\ \le C\sint_0^1
 \theta\|\Delta\mathbf Y\|_{\cQ_X([0,T])}^2\,\dd\theta\hspace{1cm}(\text{by~\eqref{eq:first-diff-operators}})\\
 &\ \le C\|h\|^2\hspace{1cm}(\text{by~\eqref{eq:first-diff-lipschitz}}).
\end{aligned}
\end{equation}
Consequently, for $0<\|h\|\le1$,
\[
 \sup_{0\le t\le T}
 \frac{\|\phi_t(a+h)-\phi_t(a)-J_t^{a,h}\|}{\|h\|}
 \le\frac{\|\mathbf R\|_{\cQ_X([0,T])}}{\|h\|}
 \le C\|h\|\rightarrow 0, \qquad \text{ as } \|h\|\to0.
\]
By the arbitrariness of $T>0$, this proves~\eqref{eq:derivative-is-J}.
\end{proof}

We assume that $\Sigma$ is a self-adjoint coefficient 
of order $5$ in the sense of Definition~\ref{def:admissible-coefficient} unless a weaker hypothesis is stated. 
We now turn to the variation of the derivative with respect to the base point.

\begin{proposition}~\label{thm:derivative-lipschitz}
For every $T,R>0$, there is a deterministic polynomial $Q_{T,R}$ such that for any $h, a_0, a_1\in \E$,
\begin{align}\label{eq:derivative-lipschitz-full}
\|J^{a_1,h}-J^{a_0,h}\|_{\cQ_X([0,T])} \le
\|a_1-a_0\|\norm{h}
\exp\left(Q_{T,R}\bigl(\|\mathbf X\|_{\gamma;[0,T]}\bigr)\right)
\end{align}
whenever $\norm{a_0},\norm{a_1}\le R$.
In particular, 
\begin{equation}
\label{eq:operator-derivative-lipschitz}
\sup_{0\le t\le T}
\norm{
D_{a_1}\phi_t
-
D_{a_0}\phi_{t}
}_{\cL(E,E)}
\le
\norm{a_1-a_0}
\exp
\left(
Q_{T,R}(\|\mathbf X\|_{\gamma;[0,T]})
\right).
\end{equation}
\end{proposition}

\begin{proof}
Let
\[
 Y^i:=Y^{a_i},\qquad
 J^i:=J^{a_i,h},\qquad
 A:=J^1-J^0,\qquad i=0,1.
\]
Subtracting the first variational equation at $a_0$ from that
at $a_1$ and using the identity
\begin{align*}
 D\Sigma(Y^1)[J^1]-D\Sigma(Y^0)[J^0]=&\ D\Sigma(Y^1)[J^1]-D\Sigma(Y^1)[J^0] +D\Sigma(Y^1)[J^0]-D\Sigma(Y^0)[J^0]\\
 =&\ D\Sigma(Y^1)[A]+\big(D\Sigma(Y^1)-D\Sigma(Y^0)\big)[J^0],
\end{align*}
we obtain
\begin{align*}
 A_t
 &=\cJ_{0,t}^{\mathbf X}
 \left(D\Sigma(Y^1)[A]\sharpact\dd\mathbf X\right)
 +\cJ_{0,t}^{\mathbf X}
 \left(F\sharpact\dd\mathbf X\right),
 \qquad A_0=0,
\end{align*}
where
\[
 F:=\big(D\Sigma(Y^1)-D\Sigma(Y^0)\big)[J^0].
\]
By Proposition~\ref{prop:linearized-integrand-controlled}
and the boundedness of $D^2\Sigma$,
\begin{equation}\label{eq:A-forcing-rough}
\begin{aligned}
 \|F\|_{\bcQ_X([0,T])}
 &\le C_{T,R}\big(1+\|\mathbf X\|_{\gamma;[0,T]}^6\big)
 \|\mathbf Y^1-\mathbf Y^0\|_{\cQ_X([0,T])}
 \|\mathbf J^0\|_{\cQ_X([0,T])}.
\end{aligned}
\end{equation}
By Propositions~\ref{prop:initial-lipschitz}
and~\ref{prop:first-variation-wellposed}, respectively,
\begin{align*}
 \|\mathbf Y^1-\mathbf Y^0\|_{\cQ_X([0,T])}
 &\le\|a_1-a_0\|
 \exp\left(Q_{T,R}\big(\|\mathbf X\|_{\gamma;[0,T]}\big)\right),\\
 \|\mathbf J^0\|_{\cQ_X([0,T])}
 &\le\|h\|
 \exp\left(Q_{T,R}\big(\|\mathbf X\|_{\gamma;[0,T]}\big)\right).
\end{align*}
Substituting these estimates into~\eqref{eq:A-forcing-rough},
we obtain, 
\begin{equation}\label{eq:A-forcing-bound}
 \|F\|_{\bcQ_X([0,T])}
 \le\|a_1-a_0\|\norm{h}
 \exp\left(Q_{T,R}\big(\|\mathbf X\|_{\gamma;[0,T]}\big)\right).
\end{equation}

Now, we derive the corresponding estimate for $A$. Proceeding as in the proof of
Proposition~\ref{prop:first-variation-wellposed},
for every $I=[u,v]\subseteq[0,T]$ with $|I|\le1$,
\[
 \|A\|_{\cQ_X(I)}
 \le P(\|\mathbf X\|_{\gamma;[0,T]})\Big(
 \|A_u\|+\|F\|_{\bcQ_X([0,T])}
 +|I|^\gamma\|A\|_{\cQ_X(I)}
 \Big),
\]
where $P$ is a deterministic polynomial with nonnegative
coefficients such that $P(\|\mathbf X\|_{\gamma;[0,T]})\ge1$.
Choosing $\delta=(2P(\|\mathbf X\|_{\gamma;[0,T]}))^{-1/\gamma}$, we obtain,
for $|I|\le\delta$,
\begin{align*}
 \|\mathbf A\|_{\cQ_X(I)}
 \le &\ 2P(\|\mathbf X\|_{\gamma;[0,T]})\big(\|A_u\|+\|F\|_{\bcQ_X([0,T])}\big)\\
 \le &\ 2P(\|\mathbf X\|_{\gamma;[0,T]})\|A_u\|
 +\|a_1-a_0\|\norm{h}
 \exp\big(Q_{T,R}(\|\mathbf X\|_{\gamma;[0,T]})\big)
 \hspace{0.5cm}(\text{by~\eqref{eq:A-forcing-bound}}),
\end{align*}
upon enlarging $Q_{T,R}$ if necessary. Since $A_0=0$, iterating the above estimate over
$N=\lceil \frac{T}{\delta}\rceil$ subintervals and applying the concatenation estimate~\eqref{eq:first-var-gluing}, we obtain
\begin{align*}
 \|A\|_{\cQ_X([0,T])}
 \le &\ C(1+\|\mathbf X\|_{\gamma;[0,T]})N^2(1+2P(\|\mathbf X\|_{\gamma;[0,T]}))^N\|F\|_{\bcQ_X([0,T])}\\
 \le &\ \|a_1-a_0\|\norm{h}
 \exp\big(Q_{T,R}(\|\mathbf X\|_{\gamma;[0,T]})\big),
\end{align*}
where the last inequality follows from
\eqref{eq:A-forcing-bound} and
\[
 N\le1+T(2P(\|\mathbf X\|_{\gamma;[0,T]}))^{\lceil\frac{1}{\gamma}\rceil}.
\]
This proves~\eqref{eq:derivative-lipschitz-full}.
Taking the supremum over $\|h\|\le1$ gives~\eqref{eq:operator-derivative-lipschitz}.
\end{proof}

Next we consider the second variational equation.

\begin{proposition}\label{prop:second-differentiability}
Under the assumptions of Proposition~\ref{prop:first-variation-wellposed}, the following assertions hold.
\begin{enumerate}
\item\label{it:second-diff}
For every $t\ge0$, the solution map $$\phi_t:\E\to\E,\qquad a\mapsto \phi_t(a)=Y^a_t$$
is twice continuously Fr\'echet differentiable.

\item\label{it:second-equation}
For $a,h,k\in\E$, the second variation $K_t^{h,k}:=D^2\phi_t(a)[h,k]$, together with
\begin{equation}\label{eq:second-integrand-chain}
 U^{h,k}=D\Sigma(Y)[K^{h,k}]+D^2\Sigma(Y)[J^h, J^k],
\end{equation}
forms a controlled process $\mathbf K^{h,k}=(K^{h,k},U^{h,k})$, which is the unique solution of
\begin{equation}\label{eq:second-variational-equation}
 K_t^{h,k}=\cJ_{0,t}^{\mathbf X}
       \bigl(U^{h,k}\sharpact\dd\mathbf X\bigr),
 \qquad K_0^{h,k}=0 .
\end{equation}

\item\label{it:second-bound}
For every $T,R>0$, there exists a deterministic polynomial $Q_{T,R}$
such that, for $\|a\|\le R$ and $h,k\in\E$,
\begin{equation}\label{eq:second-variation-bound}
 \|\mathbf K^{h,k}\|_{\cQ_X([0,T])}
 \le \norm{h}\norm{k}
 \exp \bigl(Q_{T,R}(\|\mathbf X\|_{\gamma;[0,T]})\bigr).
\end{equation}
\end{enumerate}
\end{proposition}

\begin{proof}
\textup{(\ref{it:second-diff})}
Fix $T>0$ and $a\in\E$. We first establish the continuity of
$\mathbf Z\mapsto D^2\Sigma(\mathbf Z)$
in the bilinear operator norm. By Proposition~\ref{prop:linearized-integrand-controlled}
and the controlled expansion therein with $p=2$,
for $\|\mathbf Z\|_{\cQ_X([0,T])},
\|\mathbf W\|_{\cQ_X([0,T])}\le r$, $r\ge1$,
\begin{equation}\label{eq:second-op-bounds}
\begin{aligned}
 &\|(D\Sigma(\mathbf Z)-D\Sigma(\mathbf W))
 [\mathbf H]\|_{\bcQ_X([0,T])}\le C_r\|\mathbf Z-\mathbf W\|_{\cQ_X([0,T])}
              \|\mathbf H\|_{\cQ_X([0,T])},\\
 &\|D^2\Sigma(\mathbf Z)[\mathbf H,\mathbf G]\|_{\bcQ_X([0,T])}\le C_\Sigma(1+r)^2
 \|\mathbf H\|_{\cQ_X([0,T])}
 \|\mathbf G\|_{\cQ_X([0,T])}.
\end{aligned}
\end{equation}
By compactness of
\[
 S_{\mathbf Y}:=
 \{Y_s+\lambda Y_{s,t}:
 s,t\in[0,T],\ 0\le\lambda\le1\}
\]
and continuity of $D^4\Sigma$, $D^3B_1$ and $D^3B_2$,
\[
 \omega(\rho):=
 \max_{P\in\{D^4\Sigma,D^3B_1,D^3B_2\}}
 \sup_{\substack{x\in S_{\mathbf Y}\\\|v\|\le\rho}}
 \|P(x+v)-P(x)\|
 \longrightarrow0
 \qquad\text{as }\rho\to 0.
\]
For $\|\mathbf H\|_{\cQ_X([0,T])},
\|\mathbf G\|_{\cQ_X([0,T])}\le1$, let
\[
 W:=D^2\Sigma(\mathbf Z)[\mathbf H,\mathbf G],
 \qquad
 f(Z,H,G):=D^2\Sigma(Z)[H,G],
 \qquad
 \mathbf V:=(\mathbf Z,\mathbf H,\mathbf G).
\]
The controlled expansion gives
\begin{align*}
 W^{X,i}
 &=D^2B_i(Z)[H,G][Z^X]
   +DB_i(Z)[H][G^X]+DB_i(Z)[G][H^X],\\
 W^\flat_{s,t}
 &=Df(V_s)[V^\flat_{s,t}]+\sint_0^1(1-\lambda)
 D^2f(V_s+\lambda V_{s,t})
 [V_{s,t},V_{s,t}]\,\dd\lambda.
\end{align*}
Taking differences with
$\rho:=\|\mathbf Z-\mathbf Y\|_{\cQ_X([0,T])}\le1$,
we obtain
\begin{align*}
 \|D^2B_i(Z)-D^2B_i(Y)\|_{\gamma;[0,T]}
 &\le\|D^3B_i\| \norm{Z-Y}_{\gamma;[0,T]}
       +\omega(\rho)\|Y\|_{\gamma;[0,T]},\\
 \|(D^2\Sigma(\mathbf Z)-D^2\Sigma(\mathbf Y))
 [\mathbf H,\mathbf G]\|_{\bcQ_X([0,T])}
 &\le C\bigl(\rho+\omega(\rho)\bigr).
\end{align*}
Consequently,
\begin{equation}\label{eq:second-op-cont}
\begin{aligned}
 &\sup_{\substack{\|\mathbf H\|_{\cQ_X([0,T])}\le1\\
                  \|\mathbf G\|_{\cQ_X([0,T])}\le1}}
 \|(D^2\Sigma(\mathbf Z)-D^2\Sigma(\mathbf Y))
 [\mathbf H,\mathbf G]\|_{\bcQ_X([0,T])}\le C\bigl(\rho+\omega(\rho)\bigr)
 \longrightarrow0
 \qquad\text{as }\rho\to 0.
\end{aligned}
\end{equation}

We next establish the local Lipschitz continuity of
$a\mapsto\mathbf J^{a,\Bcdot}$. For $\|v\|\le1$, set
\[
 \Delta\mathbf Y:=\mathbf Y^{a+v}-\mathbf Y^a,
 \qquad
 \mathbf Y_\theta:=\mathbf Y^a+\theta\Delta\mathbf Y,
 \qquad 0\le\theta\le1.
\]
By~\eqref{eq:first-variation-bound},
\eqref{eq:first-diff-lipschitz} and~\eqref{eq:first-diff-remainder},
\begin{equation}\label{eq:second-input}
\begin{aligned}
 \|\mathbf J^{a+v,h}\|_{\cQ_X([0,T])}\le C\|h\|,\qquad 
 \|\Delta\mathbf Y\|_{\cQ_X([0,T])}
 \le C\|v\|,\qquad
 \|\Delta\mathbf Y-\mathbf J^{a,v}\|_{\cQ_X([0,T])}
 \le C\|v\|^2.
\end{aligned}
\end{equation}
Subtracting the first variational equations at $a+v$ and $a$,
we obtain
\begin{align*}
 J_t^{a+v,h}-J_t^{a,h}
 &=\cJ_{0,t}^{\mathbf X}\Big(
 \big[D\Sigma( Y^a)
 [ J^{a+v,h}- J^{a,h}]
 +F\big]\sharpact\dd\mathbf X\Big),
\end{align*}
where
\begin{align*}
 F:=(D\Sigma( Y^{a+v})-D\Sigma( Y^a))
       [\ J^{a+v,h}]=\sint_0^1D^2\Sigma(Y_\theta)
 [\Delta Y, J^{a+v,h}]\,\dd\theta.
\end{align*}
Hence,
\begin{equation}\label{eq:second-first-variation-lipschitz}
\begin{aligned}
 \|\mathbf J^{a+v,h}-\mathbf J^{a,h}\|_{\cQ_X([0,T])}\le &\ C\|F\|_{\bcQ_X([0,T])}\hspace{1cm}(\text{by~\eqref{eq:first-diff-stability}})\\
 \le &\  C\|\Delta\mathbf Y\|_{\cQ_X([0,T])} \|\mathbf J^{a+v,h}\|_{\cQ_X([0,T])}\hspace{1cm}(\text{by~\eqref{eq:second-op-bounds}})\\
 \le &\ C\|v\|\|h\| \hspace{1cm}(\text{by~\eqref{eq:second-input}}).
\end{aligned}
\end{equation}

We now show that $a\mapsto\mathbf J^{a,\Bcdot}$
is Fr\'echet differentiable. By~\eqref{eq:second-op-bounds},
$D^2\Sigma(\mathbf Y^a)[\mathbf J^h,\mathbf J^k]
\in\bcQ_X([0,T])$.
The same contraction argument as in
Proposition~\ref{prop:first-variation-wellposed},
with
\[
 K_u^X=D\Sigma(Y_u^a)[K_u]
       +D^2\Sigma(Y_u^a)[J_u^h,J_u^k]
\]
on each subinterval starting at $u$, yields a unique solution $\mathbf K^{h,k}$ of~\eqref{eq:second-variational-equation}. 
By linearity, uniqueness and symmetry of $D^2\Sigma$,
$(h,k)\mapsto\mathbf K^{h,k}$ is symmetric and bilinear.
Moreover,
\begin{align*}
 \|\mathbf K^{h,k}\|_{\cQ_X([0,T])}
 \le &\ C\|D^2\Sigma(\mathbf Y^a)
 [\mathbf J^h,\mathbf J^k]\|_{\bcQ_X([0,T])}
 \hspace{1cm}(\text{by~\eqref{eq:first-diff-stability}})\\
 \le &\ C\|\mathbf J^h\|_{\cQ_X([0,T])}
        \|\mathbf J^k\|_{\cQ_X([0,T])}
 \hspace{1.5cm}(\text{by~\eqref{eq:second-op-bounds}})\\
 \le &\ C\norm{h}\norm{k}
 \hspace{3.9cm}(\text{by~\eqref{eq:first-variation-bound}}).
\end{align*}

It remains to estimate the remainder $ \mathbf R:=\mathbf J^{a+v,h}
             -\mathbf J^{a,h}-\mathbf K^{h,v}$. Subtracting~\eqref{eq:second-variational-equation} gives
\[
 R_t=\cJ_{0,t}^{\mathbf X}\Big(
 \big[D\Sigma(\mathbf Y^a)[\mathbf R]+G\big]
 \sharpact\dd\mathbf X\Big),
\]
where, by bilinearity and symmetry,
\begin{align*}
 G:=&\ F-D^2\Sigma(\mathbf Y^a)
          [\mathbf J^{a,h},\mathbf J^{a,v}]\\
 =&\ \sint_0^1
 \big(D^2\Sigma(\mathbf Y_\theta)
       -D^2\Sigma(\mathbf Y^a)\big)
 [\Delta\mathbf Y,\mathbf J^{a+v,h}]\,\dd\theta+D^2\Sigma(\mathbf Y^a)
 [\Delta\mathbf Y-\mathbf J^{a,v},\mathbf J^{a+v,h}]\\
 &\ +D^2\Sigma(\mathbf Y^a)
 [\mathbf J^{a,v},\mathbf J^{a+v,h}-\mathbf J^{a,h}].
\end{align*}
Consequently, for $0<\|v\|\le1$ sufficiently small,
\begin{align*}
 &\ \sup_{0\le t\le T}
 \frac{\|D\phi_t(a+v)-D\phi_t(a)
             -K_t^{\,\Bcdot,v}\|_{\mathcal L(\E,\E)}}{\|v\|}\\
 \le &\ \sup_{\|h\|\le1} \frac{\|\mathbf R\|_{\cQ_X([0,T])}}{\|v\|}\hspace{4cm}(\text{by~\eqref{eq:derivative-is-J}})\\
 \le &\ C\sup_{\|h\|\le1} \frac{\|G\|_{\bcQ_X([0,T])}}{\|v\|}
 \hspace{3.5cm}(\text{by~\eqref{eq:first-diff-stability}})\\
 \le &\  C\Big( \|\Delta\mathbf Y\|_{\cQ_X([0,T])} +\omega\big(\|\Delta\mathbf Y\|_{\cQ_X([0,T])}\big) \Big)
 \frac{\|\Delta\mathbf Y\|_{\cQ_X([0,T])}}{\|v\|}+C\frac{
 \|\Delta\mathbf Y-\mathbf J^{a,v}\|_{\cQ_X([0,T])}}{\|v\|}\\
 &\ +C\sup_{\|h\|\le1}
 \|\mathbf J^{a+v,h}-\mathbf J^{a,h}\|_{\cQ_X([0,T])}
 \hspace{3cm}(\text{by~\eqref{eq:first-variation-bound} and~\eqref{eq:second-op-bounds}-\eqref{eq:second-op-cont}})\\
 \le &\ C\bigl(\|v\|+\omega(C\|v\|)\bigr)+C\sup_{\|h\|\le1}
 \|\mathbf J^{a+v,h}-\mathbf J^{a,h}\|_{\cQ_X([0,T])}
 \hspace{1cm}(\text{by~\eqref{eq:second-input}})\\
 \le &\ C\bigl(\|v\|+\omega(C\|v\|)\bigr)
 \hspace{1cm}(\text{by~\eqref{eq:second-first-variation-lipschitz}})
\end{align*}
converges to $0$, as $\|v\|\to0$. Thus $D^2\phi_t(a)[h,k]=K_t^{h,k}$ for every $t\in[0,T]$.

Finally, we establish the continuity of $a\mapsto D^2\phi_t(a)$.
Denote by $\mathbf K_a^{h,k}$ and $\mathbf K_b^{h,k}$
the second variations at $a$ and $b$, respectively.
Subtracting the corresponding second variational equations gives
\begin{align*}
 K_{b,t}^{h,k}-K_{a,t}^{h,k}
 &=\cJ_{0,t}^{\mathbf X}\Big(
 \big[D\Sigma(Y^a)
 [K_b^{h,k}-K_a^{h,k}]
 +H\big]\sharpact\dd\mathbf X\Big),
\end{align*}
where
\begin{align*}
 H&:=\big(D\Sigma(Y^b)-D\Sigma(Y^a)\big)
       [K_b^{h,k}]+\big(D^2\Sigma(Y^b)-D^2\Sigma(Y^a)\big)
       [J^{b,h},J^{b,k}]\\
 &\quad+D^2\Sigma(Y^a)
       [J^{b,h}-J^{a,h},J^{b,k}]+D^2\Sigma(Y^a)
       [J^{a,h},J^{b,k}-J^{a,k}].
\end{align*}
Since the preceding estimates are uniform for $\|b-a\|\le1$,
we obtain, for $b$ sufficiently close to $a$,
\begin{align*}
 &\ \sup_{0\le t\le T}\|D^2\phi_t(b)-D^2\phi_t(a)\|_{\mathcal L^2(\E;\E)}\\
 \le &\ \sup_{\|h\|,\,\|k\|\le1}
 \|\mathbf K_b^{h,k}-\mathbf K_a^{h,k}\|_{\cQ_X([0,T])}\\
 \le &\ C\sup_{\|h\|,\,\|k\|\le1}\|H\|_{\bcQ_X([0,T])}
 \hspace{1cm}(\text{by~\eqref{eq:first-diff-stability}})\\
 \le &\ C\Big(
 \|\mathbf Y^b-\mathbf Y^a\|_{\cQ_X([0,T])}
 +\omega\big(\|\mathbf Y^b-\mathbf Y^a\|_{\cQ_X([0,T])}\big)
 \Big)+C\sup_{\|h\|\le1}
 \|\mathbf J^{b,h}-\mathbf J^{a,h}\|_{\cQ_X([0,T])}
 \hspace{0.5cm}(\text{by~\eqref{eq:second-op-bounds}-\eqref{eq:second-op-cont}})\\
 \le &\ C\big(\|b-a\|+\omega(C\|b-a\|)\big)+C\sup_{\|h\|\le1}
 \|\mathbf J^{b,h}-\mathbf J^{a,h}\|_{\cQ_X([0,T])}
 \hspace{1cm}(\text{by~\eqref{eq:first-diff-lipschitz}})\\
 \le &\ C\big(\|b-a\|+\omega(C\|b-a\|)\big)
 \hspace{1cm}(\text{by~\eqref{eq:second-first-variation-lipschitz}})
\end{align*}
converges to $0$ as $\|b-a\|\to0$. By the arbitrariness of $T>0$, we get $\phi_t\in C^2(\E,\E)$ for every $t\ge0$.

\medskip
\noindent\textup{(\ref{it:second-equation})}
By the proof of~\textup{(\ref{it:second-diff})},
\[
 D^2\phi_t(a)[h,k]=K_t^{h,k},
\]
where $\mathbf K^{h,k}=(K^{h,k},U^{h,k})$ is the unique solution of~\eqref{eq:second-variational-equation}
with $U^{h,k}$ given by~\eqref{eq:second-integrand-chain}.

\medskip
\noindent\textup{(\ref{it:second-bound})}
We derive the quantitative estimate for the second variation. Fix $T,R>0$ and $\|a\|\le R$. Set
\[
 M:=\|\mathbf X\|_{\gamma;[0,T]},
 \qquad
 F:=D^2\Sigma(\mathbf Y^a)[\mathbf J^h,\mathbf J^k].
\]
By Proposition~\ref{prop:global-wellposedness}
and~\eqref{eq:first-variation-bound}, there exist
deterministic polynomials $P_0,P_1$ with nonnegative
coefficients such that
\[
 \|\mathbf Y^a\|_{\cQ_X([0,T])}\le P_0(M),\qquad
 \|\mathbf J^h\|_{\cQ_X([0,T])}
 \le e^{P_1(M)}\|h\|,
 \qquad P_0(M)\ge1.
\]
Hence, by~\eqref{eq:second-op-bounds},
\begin{align*}
 \|F\|_{\bcQ_X([0,T])}
 &\le C_\Sigma(1+P_0(M))^2
 \|\mathbf J^h\|_{\cQ_X([0,T])}
 \|\mathbf J^k\|_{\cQ_X([0,T])}\\
 &\le C_\Sigma(1+P_0(M))^2
 e^{2P_1(M)}\norm{h}\norm{k}.
\end{align*}

For $I=[u,v]\subseteq[0,T]$ with $|I|\le1$, recalling that
$(K^{h,k})^X=U^{h,k}$ and $Y^X=\Sigma(Y)$, we obtain
\begin{align*}
 \|\mathbf K^{h,k}\|_{\cQ_X(I)}
 \le &\ \|K_u^{h,k}\|+C_\gamma(1+M^m)\Big(\|U_u^{h,k}\|
 +\sum_{i=1}^2\|(U^{h,k})_u^{X,i}\|+|I|^\gamma\|U^{h,k}\|_{\bcQ_X(I)}\Big)
 \hspace{1cm}(\text{by~\eqref{tag3}})\\
 \le &\ C(1+M^m)\Big( \|K_u^{h,k}\|+\|F\|_{\bcQ_X([0,T])} +|I|^\gamma(1+P_0(M))^2(1+M^4) \|\mathbf K^{h,k}\|_{\cQ_X(I)} \Big)\\
&\  \hspace{1cm}(\text{by~\eqref{eq:first-var-leading}-\eqref{tag2}})\\
 \le &\ P(M)\Big( \|K_u^{h,k}\|+\|F\|_{\bcQ_X([0,T])} +|I|^\gamma\|\mathbf K^{h,k}\|_{\cQ_X(I)} \Big),
\end{align*}
where $P$ is a deterministic polynomial with nonnegative
coefficients such that $P(M)\ge1$. Set
\[
 \delta:=(2P(M))^{-\frac{1}{\gamma}},\qquad
 N:=\lceil \frac{T}{\delta}\rceil,\qquad
 t_j:=\frac{jT}{N},\qquad I_j:=[t_j,t_{j+1}].
\]
Since $P(M)\delta^\gamma=\frac12$ and $K_0^{h,k}=0$,
\begin{align*}
 \|\mathbf K^{h,k}\|_{\cQ_X(I_j)}
 &\le2P(M)
 \bigl(\|K_{t_j}^{h,k}\|+\|F\|_{\bcQ_X([0,T])}\bigr),\\
 \|K_{t_{j+1}}^{h,k}\|+\|F\|_{\bcQ_X([0,T])}
 &\le(1+2P(M))
 \bigl(\|K_{t_j}^{h,k}\|+\|F\|_{\bcQ_X([0,T])}\bigr)\\
 &\le(1+2P(M))^{j+1}\|F\|_{\bcQ_X([0,T])}.
\end{align*}
By the concatenation estimate~\eqref{eq:first-var-gluing},
\begin{align*}
 \|\mathbf K^{h,k}\|_{\cQ_X([0,T])}
 &\le C(1+M)N^2
       \max_{0\le j<N}
       \|\mathbf K^{h,k}\|_{\cQ_X(I_j)}\\
 &\le C(1+M)N^2(1+2P(M))^N\|F\|_{\bcQ_X([0,T])}\\
 &\le C(1+M)N^2(1+2P(M))^N\times(1+P_0(M))^2
       e^{2P_1(M)}\norm{h}\norm{k}\\
 &\le\exp\bigl(Q_{T,R}(M)\bigr)\norm{h}\norm{k},
\end{align*}
where the last inequality follows from
\[
 N\le1+T(2P(M))^{\lceil\frac{1}{\gamma}\rceil},
 \qquad \log(1+x)\le x\qquad \forall x\ge0,
\]
for some deterministic polynomial $Q_{T,R}$.
This proves~\eqref{eq:second-variation-bound}.
\end{proof}

To study the corresponding unstable manifold, we introduce the following reversed version for product rough path $\mathbf X=(X,\mathbb X)$. 
Fix $T>0$. For $0\le s\le t\le T$, define 
\begin{align} \label{eq:reversed-area}
\overleftarrow X_s^{T}
:=
X_{T-s}-X_T,\qquad 
\overleftarrow{\bbX}_{s,t}^{T}[U]
:=
\left(
U\sharpact X_{T-t,T-s}
\right)
X_{T-t,T-s}
-
\bbX_{T-t,T-s}[U].
\end{align}

\begin{proposition}
\label{prop:reversal-product-rp}
If $\mathbf X$ is a geometric product rough path, then 
$\overleftarrow{\mathbf X}^{T}
=(\overleftarrow X^{T},\overleftarrow{\bbX}^{T})$ 
is a geometric product rough path, and there is a constant $C$ such that
\begin{equation}
\label{eq:reversal-roughness-bound}
\|\overleftarrow{\mathbf X}^{T}\|_{\gamma;[0,T]}
\le
C
\left(
1+\|\mathbf X\|_{\gamma;[0,T]}^2
\right).
\end{equation}
\end{proposition}

\begin{proof}
Let $(X^n,\bbx^n)$ be smooth product lifts converging to $\mathbf X$.  Define
$$\overleftarrow X_r^{n,T}:=X_{T-r}^n-X_T^n.$$  A change of variables in the classical
Riemann--Stieltjes integral gives
\begin{align*}
\overleftarrow{\bbx}_{s,t}^{n,T}[U]=&\ \sint_s^t( U\sharpact \overleftarrow X_{s,r}^{n,T})\dd\overleftarrow X_r^{n,T}\\
=&\ -\sint_{T-t}^{T-s}\left[U\sharpact (X_u^n-X_{T-s}^n)\right]d X_u^n\hspace{1cm}(\text{by taking }u=T-r)\\
=&\ -\sint_{T-t}^{T-s}[U\sharpact (X_u^n-X_{T-t}^n)]dX_u^n+\sint_{T-t}^{T-s}(U\sharpact X_{T-t,T-s}^n)dX_u^n\\
=&\ \left(U\sharpact X_{T-t,T-s}^n\right)X_{T-t,T-s}^n-\bbX_{T-t,T-s}^n[U].
\end{align*}
The right-hand side converges in $2\gamma$-H\"older norm to
\eqref{eq:reversed-area}.  Therefore the reversed pair is geometric.
The same formula, the sharp bound \eqref{eq:sharp-bound}, and the H\"older bounds give
\[\|\overleftarrow{\mathbf X}^{T}\|_{\gamma;[0,T]}
\le
C
\left(
1+\|\mathbf X\|_{\gamma;[0,T]}^2
\right). \qedhere\]
\end{proof}

The corresponding reversed equation is
\begin{equation}
\label{eq:backward-equation}
Z_r
=
y
+
\cJ_{0,r}^{\overleftarrow{\mathbf X}^{T}}
\bigl(\Sigma(Z)\sharpact\dd \overleftarrow{\mathbf X}^{T}\bigr).
\end{equation}

In the above setting, we now estimate the inverse of the first Fr\'echet derivative of the solution map associated with~~\eqref{NC-diff-eq}.

\begin{proposition}
\label{thm:flow-diffeomorphism}
For any fixed $T\ge0$, consider the solution map of~\eqref{NC-diff-eq} 
$$\phi_T:\E\to\E,\qquad a\mapsto Y_T^a.$$ Then the following assertions hold.
\begin{enumerate}
\item~\label{it-flow-diff-1} The map $\phi_T$ is a $C^2$-diffeomorphism, and its inverse is obtained by solving
\eqref{eq:backward-equation} up to time $T$.  
\item~\label{it-flow-diff-2} Moreover, for every $R>0$,
\begin{align*}
\sup_{\norm{a}\le R}
\norm{
(D_a\phi_T)^{-1}
}
\le
\exp
\left(
Q_{T,R}(\|\mathbf X\|_{\gamma;[0,T]} )
\right).
\end{align*}
\end{enumerate}
\end{proposition}

\begin{proof}    
\noindent\eqref{it-flow-diff-1}
For $T=0$, the assertion follows from $\phi_0=\mathrm{Id}_{\E}$.
Assume that $T>0$. By Proposition~\ref{prop:reversal-product-rp},
the reversed driver $\overleftarrow{\mathbf X}^{T}$ is a geometric
product rough path. Hence, by
Proposition~\ref{prop:global-wellposedness}, for every $b\in\E$,
the reversed equation
\begin{align}~\label{eq:backward-equation-b}
Z_r^b
=b+\cJ_{0,r}^{\overleftarrow{\mathbf X}^{T}}
\left(
\Sigma(Z^b)\sharpact
\dd\overleftarrow{\mathbf X}^{T}
\right),
\qquad r\in[0,T],
\end{align}
admits a unique solution. Set
\[
\varphi_r^T(b):=Z_r^b,\qquad r\in[0,T].
\]
By Definition~\ref{rmk-geo} and
Proposition~\ref{prop:reversal-product-rp}, there exists a sequence
of smooth driving paths $X^{(n)}$ with canonical lifts
$\mathbf X^{(n)}$ such that
\[
\mathbf X^{(n)}\longrightarrow\mathbf X,
\qquad
\overleftarrow{\mathbf X}^{(n),T}
\longrightarrow\overleftarrow{\mathbf X}^{T}
\]
in the product rough path topology, where $\overleftarrow X_r^{(n),T}
:=X_{T-r}^{(n)}-X_T^{(n)}$. Let $\phi_t^{(n)}$ and $\varphi_r^{(n),T}$ denote the corresponding solution map and reversed solution map, respectively. For each $a\in\E$,
\begin{align*}
\frac{\dd}{\dd r}\phi_{T-r}^{(n)}(a)
&=\Sigma\bigl(\phi_{T-r}^{(n)}(a)\bigr)
\sharpact\frac{\dd}{\dd r}\overleftarrow X_r^{(n),T},
\end{align*}
then by~\cite[Theorem~1.3]{Lyons2007}, we obtain 
\[
\varphi_r^{(n),T}\bigl(\phi_T^{(n)}(a)\bigr)
=\phi_{T-r}^{(n)}(a),
\qquad 0\le r\le T.
\]
Similarly, for every $b\in\E$,
\[
\phi_t^{(n)}\bigl(\varphi_T^{(n),T}(b)\bigr)
=\varphi_{T-t}^{(n),T}(b),
\qquad 0\le t\le T.
\]
Consequently,
\begin{align*}
\varphi_T^{(n),T}\circ\phi_T^{(n)}
=\phi_T^{(n)}\circ\varphi_T^{(n),T}
=\mathrm{Id}_{\E}.
\end{align*}

We verify the time-reversal identity at the level of rough
integrals. For $0\le s<t\le T$ and $y\in\E$, set
\[
\mathcal A_{s,t}^{\mathbf X^{(n)}}(y)
:=
\sint_s^t
D\Sigma(y)
\bigl[\Sigma(y)\sharpact X_{s,v}^{(n)}\bigr]
\sharpact\dd X_v^{(n)}.
\]
By the factorization of $D\Sigma$ in
Proposition~\ref{prop:linearized-integrand-controlled},
$\mathcal A_{s,t}^{\mathbf X^{(n)}}(y)$ is a sum of the two
product L\'evy area contractions. Thus
\[
\mathcal A_{s,t}^{\mathbf X^{(n)}}(y)
\longrightarrow\mathcal A_{s,t}^{\mathbf X}(y),
\qquad
\mathcal A_{s,t}^{\overleftarrow{\mathbf X}^{(n),T}}(y)
\longrightarrow
\mathcal A_{s,t}^{\overleftarrow{\mathbf X}^{T}}(y).
\]
For $0\le r<q\le T$, put $s=T-q$ and $t=T-r$. By a change of
variables,
\begin{align*}
\mathcal A_{r,q}^{\overleftarrow{\mathbf X}^{(n),T}}(y)
&=-\sint_s^t
D\Sigma(y)
\bigl[\Sigma(y)\sharpact
(X_v^{(n)}-X_t^{(n)})\bigr]
\sharpact\dd X_v^{(n)}\\
&=-\mathcal A_{s,t}^{\mathbf X^{(n)}}(y)
+D\Sigma(y)
\bigl[\Sigma(y)\sharpact X_{s,t}^{(n)}\bigr]
\sharpact X_{s,t}^{(n)}.
\end{align*}
Letting $n\to\infty$, we obtain
\begin{equation}\label{eq:reversed-area-contraction}
\begin{aligned}
\mathcal A_{r,q}^{\overleftarrow{\mathbf X}^{T}}(y)
&=-\mathcal A_{s,t}^{\mathbf X}(y)
+D\Sigma(y)
\bigl[\Sigma(y)\sharpact X_{s,t}\bigr]
\sharpact X_{s,t}.
\end{aligned}
\end{equation}
Let $Y_t :=\phi_t(a)$ and $\widetilde Z_r:=Y_{T-r}$.
By Lemma~\ref{thm:deya-integral},
\begin{align*}
Y_{s,t}
&=\Sigma(Y_s)\sharpact X_{s,t}
+\mathcal A_{s,t}^{\mathbf X}(Y_s)
+O(|t-s|^{3\gamma}),\\
\Sigma(Y_t)-\Sigma(Y_s)
&=D\Sigma(Y_s)
\bigl[\Sigma(Y_s)\sharpact X_{s,t}\bigr]
+O(|t-s|^{2\gamma}).
\end{align*}
Moreover, by the boundedness of the derivatives of $\Sigma$,
\[
\norm{
\mathcal A_{s,t}^{\mathbf X}(Y_t)
-\mathcal A_{s,t}^{\mathbf X}(Y_s)}
\le C\norm{Y_t-Y_s}|t-s|^{2\gamma}
\le C|t-s|^{3\gamma}.
\]
Since $\overleftarrow X_{r,q}^{T}=-X_{s,t}$,
it follows from~\eqref{eq:reversed-area-contraction} that
\begin{align*}
\widetilde Z_{r,q}
&=-Y_{s,t}\\
&=-\Sigma(Y_t)\sharpact X_{s,t}
-\mathcal A_{s,t}^{\mathbf X}(Y_t)+D\Sigma(Y_t)\bigl[\Sigma(Y_t)\sharpact X_{s,t}\bigr]\sharpact X_{s,t}+O(|t-s|^{3\gamma})\\
&=\Sigma(\widetilde Z_r)\sharpact
\overleftarrow X_{r,q}^{T}
+\mathcal A_{r,q}^{\overleftarrow{\mathbf X}^{T}}
(\widetilde Z_r)
+O(|q-r|^{3\gamma}).
\end{align*}
In particular, $(\widetilde Z,\Sigma(\widetilde Z))
\in\cQ_{\overleftarrow X^{T}}([0,T])$. Since $3\gamma>1$, uniqueness in the sewing lemma yields
\[
\widetilde Z_r
=\phi_T(a)
+\cJ_{0,r}^{\overleftarrow{\mathbf X}^{T}}
\left(
\Sigma(\widetilde{Z})
\sharpact\dd\overleftarrow{\mathbf X}^{T}
\right).
\]
By uniqueness of the solution to reversed equation~\eqref{eq:backward-equation-b},
\[
\varphi_r^T(\phi_T(a))
=\widetilde Z_r
=\phi_{T-r}(a).
\]
Taking $r=T$, we obtain
\[
\varphi_T^T\circ\phi_T=\mathrm{Id}_{\E}.
\]
Applying the same argument to the reversed driver and noting that reversing time twice on $[0,T]$ recovers the original increments 
of $\mathbf X$, we obtain
\[
\phi_T\circ\varphi_T^T=\mathrm{Id}_{\E}.
\]
Consequently, $\phi_T$ is bijective and $\phi_T^{-1}=\varphi_T^T$.

By Proposition~\ref{prop:second-differentiability}%
-\eqref{it:second-diff}, we have $\phi_T\in C^2(\E,\E)$. Since the reversed driver
$\overleftarrow{\mathbf X}^{T}$
is also a geometric product rough path,
the same proposition applies to the reversed
equation~\eqref{eq:backward-equation}. Hence
\[
\phi_T^{-1}=\varphi_T^T\in C^2(\E,\E).
\]
Consequently, $\phi_T$ is a $C^2$-diffeomorphism. 

\eqref{it-flow-diff-2}  
Since $\varphi_T^T=\phi_T^{-1}$ and both maps are $C^2$-diffeomorphisms, differentiating the two inverse identities at $a$ and
$b=\phi_T(a)$, respectively, yields
\[
 D\varphi_T^T(b)\,D\phi_T(a)=\mathrm{Id}_{\E},\qquad 
 D\phi_T(a)\,D\varphi_T^T(b)=\mathrm{Id}_{\E}.\]
Thus $(D\phi_T(a))^{-1}=D\varphi_T^T(\phi_T(a))$. Set $M=\|\mathbf X\|_{\gamma;[0,T]}$ and
$\overleftarrow M=\|\overleftarrow{\mathbf X}^{T}\|_{\gamma;[0,T]}$.
By~\eqref{eq:first-var-base-bound} and~\eqref{eq:reversal-roughness-bound},
\[
 \|\phi_T(a)\|\le 1+P_T(\|a\|,M),\qquad
 \overleftarrow M\le P_{\mathrm{rev}}(M),
\]
where polynomials $P_T$ and $P_{\mathrm{rev}}$ have nonnegative coefficients. Applying~\eqref{eq:derivative-is-J} and~\eqref{eq:first-variation-bound}
to the reversed equation~\eqref{eq:backward-equation}, we obtain
\begin{align*}
 \|D\varphi_T^T(b)\|_{\mathcal L(\E,\E)}
 \le \exp\bigl(\widetilde Q_T(\|b\|,\overleftarrow M)\bigr),
 \qquad \forall b\in\E.
\end{align*}
Since $\widetilde Q_T$ is nondecreasing in each variable, for every $R>0$, one has
\[
 \begin{aligned}
 \sup_{\|a\|\le R}\|(D\phi_T(a))^{-1}\|_{\mathcal L(\E,\E)}
 =\sup_{\|a\|\le R}
   \|D\varphi_T^T(\phi_T(a))\|_{\mathcal L(\E,\E)} 
 \le \exp\bigl(Q_{T,R}(M)\bigr),
 \end{aligned}
\]
where the deterministic polynomial $Q_{T,R}$ is given by
\[
 Q_{T,R}(M):=
 \widetilde Q_T\bigl(1+P_T(R,M),P_{\mathrm{rev}}(M)\bigr).
\]This completes the proof.
\end{proof}

\section{Stationary points and the nonlinear remainder estimates}

In this section, we pass from the pathwise solution theory to long-time random dynamics. Let 
$(\Omega,\mathcal F,\Pp,\{\theta_t\}_{t\in\mathbb R})$ be an invertible measure-preserving dynamical system. Let $\mathbf X:\Omega\to  \mathcal D^\gamma(\mathbb R, \E)$ be a geometric product rough path cocycle in the sense of Definition~\ref{def:product-rp-cocycle}. 
The fixed self-adjoint coefficient is of order $5$.

\subsection{The solution cocycle of random non-commutative rough differential equations}\label{subsec:solution-cocycle}
In this subsection, we combine the cocycle property of the geometric product rough path
with pathwise invertibility to show that the solution maps form a
measurable two-sided cocycle of $C^2$-diffeomorphisms.

Consider the random version of~\eqref{integ-eq-nc-rde}:
\begin{align}~\label{random-eq:integ-nc-rde}
Y_t^{\omega,a}
  =a+\cJ_{0,t}^{\mathbf X(\omega)}
       \bigl(\Sigma(\mathbf Y^{\omega,a})
                              \sharpact\dd\mathbf X(\omega)\bigr),\qquad a\in \E,\qquad t\in\mathbb R_+.
\end{align}
For each $\omega\in \Omega$, we denote by $(Y^{\omega,a},\Sigma(Y^{\omega,a}))$ the random solution to~\eqref{random-eq:integ-nc-rde} with $Y_0(\omega)=a\in \E$. 
In particular, \eqref{random-eq:integ-nc-rde} can reduce to the random version for~\eqref{NC-diff-eq}, that is, the random non-commutative rough differential equation:
\begin{align}~\label{eq-random-NC-DE}
dY_t(\omega)=\Sigma(Y_t(\omega))\sharpact dX_t(\omega).
\end{align}
The map
$$\Phi(\cdot,\omega,a):=Y^{\omega,a}:\mathbb R_+\to \E,\qquad t\mapsto Y^{\omega,a}_t.$$
is the random solution to~\eqref{eq-random-NC-DE}, which is the main map we will study below. 
In order to consider the cocycle property of solution map $$\Phi(t,\omega,\cdot):\E\to \E,\qquad a\mapsto Y^{\omega,a}_t,\qquad \forall t\in\mathbb R_+, \omega\in \Omega,$$ we expose the following result.

\begin{lemma}
\label{prop:integral-shift}
Let $\mathbf X$ be a product rough path cocycle, let $s\in\R$, and let $(U,U^{X,1},U^{X,2})$ be a controlled
biprocess on $[s,s+T]$ over $X(\omega)$ in the sense of Definition~\ref{def:controlled-process}-\eqref{it2-controlled-process}.  Define
\[
U^{(s)}_r:=U_{s+r},\qquad U_r^{(s) X,1}:=U_{s+r}^{X,1},\qquad U_r^{(s) X,2}:=U_{s+r}^{X,2}
\qquad
0\le r\le T.
\]
Then
\begin{equation}
\label{eq:integral-shift}
\cJ_{s,s+t}^{\mathbf X(\omega)}
(U\sharpact\dd \mathbf X(\omega))
=
\cJ_{0,t}^{\mathbf X(\theta_s\omega)}
(U^{(s)}\sharpact\dd \mathbf X(\theta_s\omega)),
\qquad
0\le t\le T.
\end{equation}
\end{lemma}

\begin{proof}
For $n\in\mathbb N_0$, let $$\pi=\{s=t_0<\cdots<t_n=s+t\},\qquad \pi-s=\{0=t_0-s<\cdots<t_n-s=t\}.$$ 
By~\eqref{eq:product-cocycle} and the definition of $U^{(s)}$,
\[
 M_{t_j,t_{j+1}}^{\mathbf X(\omega)}(U)
 =
 M_{t_j-s,t_{j+1}-s}^{\mathbf X(\theta_s\omega)}(U^{(s)}),
 \qquad j=0,\ldots,n-1.
\]
Therefore the corrected Riemann sums are equal for every partition.  Passing to the limit in
Lemma~\ref{thm:deya-integral} gives \eqref{eq:integral-shift}.
\end{proof}

Next, we consider the cocycle property of the random solution to~\eqref{eq-random-NC-DE} under the pathwise initial condition $Y_0(\omega)\in \E$.

\begin{theorem}~\label{thm:solution-cocycle}
The map
$$\Phi:\R\times\Omega\times\E\to\E,\qquad (t,\omega,a)\mapsto Y_t^{\omega,a}$$  is measurable and satisfies
\begin{equation}
\label{eq:solution-cocycle-identity}
\Phi(t+s,\omega,a)
=
\Phi
\left(
t,\theta_s\omega,\Phi(s,\omega,a)
\right)
\end{equation}
for all $s,t\in \mathbb R$. In this case, we refer to $\Phi$ as the solution cocycle for~\eqref{eq-random-NC-DE}. 
\end{theorem}

\begin{proof}
For fixed $t$ and $a$, the measurability of
$\omega\mapsto\Phi(t,\omega,a)$ follows from the
measurability of the driving rough path and the fact
that measurability is preserved at each Picard iteration
and under pointwise limits. Then joint measurability follows from the continuity of
$(t,a)\mapsto\Phi(t,\omega,a)$ and the separability
of $\mathbb R_+\times \E$. Joint measurability for negative times follows from the joint
measurability of the inverse family of the positive-time maps
and of the base flow, while $C^2$-regularity in the state
variable follows from the variational and time-reversal results. 

It remains to prove the cocycle identity~\eqref{eq:solution-cocycle-identity}. Fix $s\ge0$ and define 
\begin{align*} 
Y^{(s)}(\omega): \mathbb R\to \E,\qquad r\mapsto 
Y_r^{(s)}(\omega):=
Y_{s+r}^{\omega,a}.
\end{align*}
By additivity of the rough integral and Lemma~\ref{prop:integral-shift},
\begin{align*}
Y_r^{(s)}(\omega)=&\ Y_{s+r}^{\omega,a}=
Y_s^{\omega,a}+\cJ_{0,r}^{\mathbf X(\theta_s\omega)}
\bigl(\Sigma(Y^{(s)} (\omega))\sharpact\dd \mathbf X(\theta_s\omega)\bigr),\\
Y_{s+r}^{\omega,a}=&\ Y_s^{\omega,a}+\mathcal J_{s,s+r}^{\mathbf X(\omega)}(\Sigma(Y(\omega))\sharpact d\mathbf X(\omega)).
\end{align*}
Therefore $Y^{(s)}$ is the solution in the shifted environment $\theta_s\omega$ with
initial value $Y_s^{\omega,a}$.  Uniqueness in Lemma~\ref{prop:global-wellposedness} gives
\begin{align*}
\Phi(s+t,\omega,a)=&\ Y_{s+t}^{\omega,a}
= Y_t^{(s)}(\omega)=Y_t^{\theta_s\omega,Y_s^{\omega,a}}
= \Phi(t,\theta_s\omega,Y_s^{\omega,a})\\
=&\ \Phi(t,\theta_s\omega,\Phi(s,\omega,a)),
\end{align*}
which is \eqref{eq:solution-cocycle-identity}. By symmetry, and
$$\Phi(t,\omega,z):=\Phi(-t,\theta_t \omega, \cdot)^{-1}(z),\qquad t\in \mathbb R_{<0},$$
the result still holds for $s\le 0$. Combining this with the above, we complete the proof.
\end{proof}

Combining Theorem~\ref{thm:solution-cocycle} with the pathwise 
$C^2$-regularity and derivative estimates established in Section~\ref{sec:differentiability}, we obtain the following result.

\begin{corollary}
\label{cor:C2-rds}
The solution cocycle $\Phi$ is a measurable $C^2$-random
dynamical system on $\E$.
Moreover, for every $T,R>0$, there exists a deterministic
polynomial $Q_{T,R}$ such that
\small{\begin{align}\label{eq:C2-rds-bound}
&\ \max\Big\{
\sup_{a\in B_R}\norm{D_a\Phi(T,\omega,a)}, \sup_{a\in B_R}\norm{(D_a\Phi(T,\omega,a))^{-1}}, \sup_{a\in B_R}\norm{D_a^2\Phi(T,\omega,a)},
\operatorname{Lip}_{B_R}\bigl(D_a\Phi(T,\omega,\cdot)\bigr)
\Big\}\nonumber\\
\le &\ 
\exp\left(
Q_{T,R}\bigl(
\norm{\mathbf X(\omega)}_{\gamma;[0,T]}
\bigr)
\right),
\end{align}}
where $B_R:=\{a\in\E:\norm{a}\le R\}$ and
\[
\operatorname{Lip}_{B_R}
\bigl(D_a\Phi(T,\omega,\cdot)\bigr)
:=
\sup_{\substack{a,b\in B_R\\a\ne b}}
\frac{
\norm{D_a\Phi(T,\omega,a)-D_a\Phi(T,\omega,b)}
}{
\norm{a-b}
}.
\]
\end{corollary}

\begin{proof}
The joint measurability and the cocycle property follow
from Theorem~\ref{thm:solution-cocycle}.
By Propositions~\ref{prop:second-differentiability}
and~\ref{thm:flow-diffeomorphism},
$\Phi(t,\omega,\cdot)$ is a $C^2$-diffeomorphism of
$\E$ for every $t\ge0$. 
By~\eqref{eq:first-variation-bound}
and~\eqref{eq:second-variation-bound},
for $j=1,2$ and $0\le s<t\le T$,
\[
\sup_{a\in B_R}
\norm{
D_a^j\Phi(t,\omega,a)
-D_a^j\Phi(s,\omega,a)
}
\le C_{T,R}(\omega)|t-s|^\gamma.
\]
Consequently,
\begin{align*}
&\ \norm{
D_a^j\Phi(t,\omega,a)
-D_a^j\Phi(s,\omega,b)
}\\
\le &\ 
C_{T,R}(\omega)|t-s|^\gamma
+\norm{
D_a^j\Phi(s,\omega,a)
-D_a^j\Phi(s,\omega,b)
}\quad\longrightarrow0
\qquad\text{as }(t,a)\to(s,b).
\end{align*}
Hence $\Phi$ is a measurable $C^2$-random dynamical
system. 

The first three bounds in~\eqref{eq:C2-rds-bound}
follow from Propositions~\ref{prop:first-variation-wellposed},
\ref{thm:first-differentiability},
\ref{prop:second-differentiability}
and~\ref{thm:flow-diffeomorphism}. 
Finally, by the mean value inequality and the convexity of $B_R$,
for any $a,b\in B_R$, we have
\begin{align*}
 &\norm{D_a\Phi(T,\omega,\cdot)-D_b\Phi(T,\omega,\cdot)}\\
 \le &\ \norm{a-b}\sup_{c\in B_R}
 \norm{D_c^2\Phi(T,\omega,\cdot)}\\
 \le &\ \norm{a-b}
 \exp\left(
 Q_{T,R}\bigl(\norm{\mathbf X(\omega)}_{\gamma;[0,T]}\bigr)
 \right).
\end{align*}
Combining the above estimates and enlarging $Q_{T,R}$
if necessary, we obtain~\eqref{eq:C2-rds-bound}.
\end{proof}

\subsection{Stationary points and the Lyapunov exponents}\label{sec:stationary-met}
In this subsection, we first linearize the solution cocycle along a given stationary point. Then we apply the multiplicative ergodic theorem under suitable moment assumptions to obtain the Lyapunov exponents and their invariant splitting.

\begin{definition}~\cite{Arnold1998}~\label{def:stationary-point}
Let $\Phi:\mathbb R \times\Omega\times \E\to \E$ be a measurable cocycle. 
A measurable map $$Y:\Omega\to \E,\qquad \omega\mapsto Y_\omega$$ is called a {\bf stationary point} of the cocycle $\Phi$ if
\begin{align*} 
\Phi(t,\omega,Y_\omega)=Y_{\theta_t\omega},
\qquad
\forall t\ge0,\,\omega\in\Omega.
\end{align*}
\end{definition}

For the remainder of the paper, assume that the solution
cocycle admits a stationary point $Y:\Omega\to \E$ in the sense of Definition~\ref{def:stationary-point}. Fix one
such $Y$. Since $\Phi$ is an invertible cocycle, the stationarity identity extends to all $t\in\mathbb R$. 
Fix a stationary point $Y:\Omega\to \E$.  Define
\begin{align*} 
\Psi(t,\omega,\cdot):=
D_{Y_\omega}\Phi(t,\omega,\cdot)
\in\cL(\E,\E).
\end{align*}

\begin{proposition}
\label{prop:Psi-linear-cocycle}
The measurable map $$\Psi: \mathbb R\times \Omega\times \E\rightarrow \E,\qquad (t,\omega,a) \mapsto D_{Y_\omega}\Phi(t,\omega,a) $$ is an invertible linear cocycle, i.e., for any $a\in \E,\, s,t\in \mathbb R$, and $\omega\in \Omega$,
\begin{align}
\Psi(t+s,\omega,a)=&\ \Psi(t,\theta_s\omega,\Psi(s,\omega,a)),~\label{eq:Psi-cocycle}\\
\Psi(t,\omega,\cdot)^{-1}=&\ D_{Y_{\theta_t\omega}}\Phi(t,\omega,\cdot)^{-1}.~\label{eq:Psi-invertible}
\end{align}
\end{proposition}

\begin{proof}
For each basis vector $e_j$ of $\E$,
\[
D_{Y_\omega}\Phi(t,\omega,\cdot)[e_j]
=
\lim_{\varepsilon\to0}
\frac{
\Phi(t,\omega,Y_\omega+\varepsilon e_j)
-\Phi(t,\omega,Y_\omega)
}{\varepsilon}.
\]
Since $\Phi$ is jointly measurable by
Theorem~\ref{thm:solution-cocycle} and $Y$ is measurable
by the definition of a stationary point,
the map $(t,\omega)\mapsto\Psi(t,\omega,e_j)$
is measurable as a pointwise limit of measurable maps. 
Thus $(t,\omega)\mapsto\Psi(t,\omega,\cdot)$ is measurable
as a map into $\mathcal L(\E,\E)$. The cocycle identity gives
\[
 \Psi(-t,\omega,\cdot)=\Psi(t,\theta_{-t}\omega,\cdot)^{-1},
 \qquad t\ge0.
\]
Differentiate the nonlinear cocycle identity
\eqref{eq:solution-cocycle-identity} at $a=Y_\omega\in \E$.  Since
$\Phi(s,\omega,Y_\omega)=Y_{\theta_s\omega}$, the chain rule gives
\[
D_{Y_\omega}\Phi(t+s,\omega,\cdot)
=
D_{Y_{\theta_s\omega}}\Phi(t,\theta_s\omega,\cdot)\circ
D_{Y_\omega}\Phi(s,\omega,\cdot),\]
which is \eqref{eq:Psi-cocycle}.  Invertibility and
\eqref{eq:Psi-invertible} follow from Proposition~\ref{thm:flow-diffeomorphism}. 
\end{proof}

From now on, we assume that $(\Omega,\mathcal F,\mathbb P,\{\theta_t\}_{t\in\mathbb R})$ is an ergodic invertible measure-preserving dynamical system unless 
otherwise stated. Let $Y:\Omega\to \E$ be a stationary point of the solution cocycle $\Phi$ in the sense of Theorem~\ref{thm:solution-cocycle}.  

Fix $t_0>0$ and define the {\bf time-$t_0$ map} by
\begin{align*}
F_\omega: \E\to \E, \qquad z\mapsto 
\Phi(t_0,\omega,Y_\omega+z)-\Phi(t_0,\omega,Y_{\omega}).
\end{align*}
The linear part of $F_{\omega}$ is
\[L_\omega:=D_{Y_\omega}\Phi(t_0,\omega,\cdot)=\Psi(t_0,\omega,\cdot),\]
and the {\bf nonlinear remainder} of $F_\omega$ is
\begin{align*} 
P_\omega(z):=F_\omega(z)-L_\omega (z)=\Phi(t_0,\omega,Y_\omega+z)-Y_{\theta_{t_0}\omega}-D_{Y_\omega}\Phi(t_0,\omega,z).
\end{align*}

\begin{definition}~\cite{Arnold1998}~\label{def:tempered}
Let $(\Omega,\mathcal F,\mathbb P,\{\theta_t\}_{t\in\mathbb R})$ be an invertible measure-preserving dynamical system in the sense of Definition~\ref{def:metric-dynamical-system}. A random variable $\rho:\Omega\to[0,\infty)$ is called {\bf tempered} (resp.~$\theta_{t_0}$-tempered) if
\[\lim_{t\to \pm\infty}\frac{1}{|t|}\log^{+}\rho(\theta_t\omega)=0,\qquad (\text{resp.~}
\lim_{|n|\to\infty}
\frac1{|n|}
\log^+\rho(\theta_{nt_0}\omega)=0),\]
for almost every $\omega$.
\end{definition}

\begin{remark}~\cite[Proposition~4.13]{Arnold1998}~\label{lem:integrable-implies-tempered}
If $f:\Omega\to[0,\infty)$ belongs to $L^1(\Omega)$, then 
\begin{align*}
\lim_{n\to\pm\infty}
\frac1{\abs n}
f(\theta_{nt_0}\omega)=0
\end{align*}
almost surely. In light of the property established above, to prove that $\rho$ is tempered, it suffices to show that $\log^+\rho(\omega) \in L^1(\Omega)$.
\end{remark}

In the case where the state space is the finite-dimensional real vector space $\E$ of self-adjoint operators, in connection with the multiplicative ergodic theorem~\cite{Arnold1998,Oseledets1968}, we have the following result.

\begin{proposition}\label{thm:operator-met}
For fixed $t_0>0$, suppose 
\begin{align*}
\norm{Y_\omega}\in\bigcap_{p\ge1}L^p(\Omega),
\qquad
\|\mathbf X(\omega)\|_{\gamma;[0,t_0]}
\in
\bigcap_{p\ge1}L^p(\Omega).
\end{align*}
Then on a full measure set $\Omega_\ast\subset\Omega$ 
that is invariant under $\theta_t$, there is a sequence of deterministic values~(Lyapunov exponents)
\[\mu_1>\mu_2>\cdots>\mu_k,\]
and measurable nonzero linear subspaces $H_\omega^1,\ldots,H_\omega^k
\subseteq\E$ 
such that
\begin{enumerate}
\item $\E=H_\omega^1\oplus\cdots\oplus H_\omega^k$.
\item for every $1\le i\le k$, $\Psi(t,\omega,H_\omega^i)=H_{\theta_t\omega}^i$.
\item with the convention that 
$\Psi(t,\omega,h):=\Psi(-t,\theta_t \omega,\cdot)^{-1}(h)$ for $t\in \mathbb R_{<0}$, we have
\[
\lim_{t\to\pm\infty}
\frac{1}{|t|}
\log
\norm{\Psi(t,\omega,h)}
=\pm\mu_i\Longleftrightarrow 0\ne h\in H_\omega^i.\]
\end{enumerate}
\end{proposition}

\begin{proof}
For fixed $t_0\in\mathbb R_{>0}$,
\begin{align*}
M_{\mathrm{lin}}(\omega):=&\ \sup_{0\le t\le t_0}\log^+ \|\Psi(t,\omega,\cdot)\|+\sup_{0\le t\le t_0}\log^+\|\Psi(t,\omega,\cdot)^{-1}\|\\
\le &\ Q_T(\|Y_\omega\|,\|\mathbf X(\omega)\|_{\gamma;[0,t_0]}).
\end{align*}
Since $\|Y_\omega\|,\|\mathbf X(\omega)\|_{\gamma;[0,t_0]}\in \bigcap_{p\ge1}L^p(\Omega)$, as well as $Q_T$ is a polynomial type function, $$Q_T(\|Y_\omega\|,\|\mathbf X(\omega)\|_{\gamma;[0,t_0]})\in L^1(\Omega).$$ Then, $M_{\mathrm{lin}}(\omega)\in L^1(\Omega)$, and so
\begin{align*}
&\ \sup_{0\le t\le t_0}\log^+(\|\Psi(t_0-t,\theta_t \omega,\cdot)\|)\\
=&\ \sup_{0\le t\le t_0}\log^+(\|D_{Y_{\theta_t \omega}}\Phi(t_0-t,\theta_t\omega,\cdot)\|)\\
\le &\ \sup_{0\le t\le t_0}Q\left(\|Y_{\theta_t \omega}\|,\|\mathbf X(\omega)\|_{\gamma;[0,t_0]}\right)\hspace{1cm}(\text{by \eqref{eq:first-variation-bound},~\eqref{eq:derivative-is-J} and }\mathbf X_{0,t_0-t}(\theta_t \omega)=\mathbf X_{t,t_0}(\omega))\\
\le &\ \sup_{0\le t\le t_0} Q(\|\Phi(t,\omega,Y_\omega)\|,\|\mathbf X(\omega)\|_{\gamma;[0,t_0]})\hspace{1cm}(\text{by }\Phi(t,\omega,Y_\omega)=Y_{\theta_t\omega})\\
\le &\ \sup_{0\le t\le t_0} Q(\|Y_{\omega}\|,\|\mathbf X(\omega)\|_{\gamma;[0,t_0]})\hspace{1cm}(\text{by \eqref{eq:global-solution-bound}})\\
\in &\ L^1(\Omega).
\end{align*}
Thus, we complete the proof by applying~\cite[Theorem~3.4.11]{Arnold1998} or~\cite[Theorem~1.21]{GhaniRiedel2023}.
\end{proof}

\section{Local (un)stable manifolds and local center manifolds}~\label{sec-manifolds}
In this section, we establish the existence of local stable, unstable and center manifolds near the stationary point. 
Whenever the corresponding Lyapunov exponents occur, define
\[S_\omega:=
\bigoplus_{\mu_i<0}H_\omega^i,\qquad 
U_\omega:=
\bigoplus_{\mu_i>0}H_\omega^i,\qquad 
C_\omega:=
\bigoplus_{\mu_i=0}H_\omega^i.\]
We adopt the convention that an empty direct sum
is the zero subspace $\{0\}$. 
We begin by considering the local stable manifold. Assume that at least one Lyapunov exponent is negative and define the slowest stable exponent
\[
\mu^-
:=
\max\{\mu_i:\mu_i<0\}.\]
For the sake of conciseness, we give the following definition.

\begin{definition}
\label{def:local-stable-set}
For $0<\nu<-\mu^-$ and a positive random radius $r(\omega)$, define the {\bf local
$\nu$-stable set} by
\[
\cS_{\nu,r}(\omega)
:=
\Big\{
z\in\E:\ 
\sup_{n\ge0}
\exp(\nu nt_0)
\norm{
\Phi(nt_0,\omega,z)-Y_{\theta_{nt_0}\omega}
}
<
r(\omega)
\Big\}.\]
\end{definition}

We are now ready to pass from the negative Lyapunov directions to the local stable manifold.

\begin{theorem}[Local stable manifold]\label{thm:local-stable-manifold}
Assume the hypotheses of Proposition~\ref{thm:operator-met} and suppose that $\mu_i<0$ for some $1\leq i\leq k$.  Let
$0<\nu<-\mu^-$.  Then there is a $\theta_{t_0}$-invariant subset
$\Omega_s\subseteq \Omega$ of full measure and, for every $\omega\in\Omega_s$, an immersed
$C^1$-submanifold $W_{\loc}^{s,\nu}(\omega)\subseteq\E$ with the following properties. We call the submanifold $W_{\loc}^{s,\nu}(\omega)$ the {\bf local stable manifold} of $Y_\omega$ with rate $\nu$.
\begin{enumerate}
\item There exist positive random variables $r_1^{s,\nu}(\omega)$ and $r_2^{s,\nu}(\omega)$ such that
\[\liminf_{n\to \infty}\frac{1}{n}\log r_i^{s,\nu}(\theta_{nt_0}\omega)\ge 0, \qquad i=1,2\]
and
\[\cS_{\nu,r_1^{s,\nu}}(\omega)
\subseteq
W_{\loc}^{s,\nu}(\omega)
\subseteq
\cS_{\nu,r_2^{s,\nu}}(\omega).\]
\item The tangent space $T_{Y_\omega}W_{\loc}^{s,\nu}(\omega)$ to the stable manifold $W_{\loc}^{s,\nu}(\omega)$ at $Y_\omega$ is $S_\omega$. 

\item If $0<\nu_1\le\nu_2<-\mu^-$, then
\[
W_{\loc}^{s,\nu_2}(\omega)
\subseteq
W_{\loc}^{s,\nu_1}(\omega),\]
and for all sufficiently large $n$,
\[\Phi\left(nt_0,\omega,W_{\loc}^{s,\nu_1}(\omega)\right)\subseteq W_{\loc}^{s,\nu_2}(\theta_{nt_0}\omega).\]
\item Finally, for every $z\in W_{\loc}^{s,\nu}(\omega)$,
\[
\limsup_{n\to\infty}
\frac1{nt_0}
\log
\norm{
\Phi(nt_0,\omega,z)-Y_{\theta_{nt_0}\omega}
}
\le
\mu^-,\]
and
\[
\limsup_{n\to \infty}\frac 1{nt_0} \log \Big[ \sup\Big \{\frac{\|\Phi(nt_{0},\omega,\bar{z})-\Phi(nt_{0},\omega,z)\|}{\|\bar{z}-z\|},\, 
\bar{z}\neq z,\, \text{and } \bar{z},z\in  W_{\loc}^{s,\nu}(\omega) \Big \} \Big ]\le \mu^{-}.
\]
\end{enumerate}
\end{theorem}

\begin{proof}
We verify the hypotheses of the abstract stable manifold theorem~\cite[Theorem~2.10]{GhaniRiedel2023}.
First, by Proposition~\ref{prop:first-variation-wellposed}-\eqref{it-02} and Remark~\ref{thm:first-differentiability}, we deduce that
\begin{align}~\label{condi:integ}
\log^{+}\|D_{Y_\omega}\Phi(t_0,\omega,\cdot)\|\in L^1(\Omega).
\end{align}

Second, for~\cite[condition~(2.5)]{GhaniRiedel2023}, there is a measurable random variable $$ G:\Omega\to \mathbb R_{+},\qquad \omega\mapsto G(\omega)$$ such that
\begin{align*}
\|P_\omega(z_1)-P_\omega(z_0)\|=&\ \|\sint_0^1\Big[DF_\omega\left(z_0+\vartheta(z_1-z_0)\right)-L_\omega\Big][z_1-z_0]\,\dd\vartheta\|\\
&\ \hspace{1cm}(\text{by the fundamental theorem of calculus})\\
=&\ \|\sint_0^1 D_{Y_\omega +z_\vartheta}\Phi(t_0,\omega,z_1-z_0)d\vartheta-D_{Y_\omega}\Phi(t_0,\omega,z_1-z_0)\|\\
\le &\ \sint_0^1\| D_{Y_\omega +z_\vartheta}\Phi(t_0,\omega,z_1-z_0)-D_{Y_\omega}\Phi(t_0,\omega,z_1-z_0)\|d\vartheta\\
\le &\ \sint_0^1\|z_\vartheta\|\cdot \|z_1-z_0\|\cdot \exp(Q_{t_0}(\|Y_\omega\|,\|\mathbf X(\omega)\|_{\gamma;[0,t_0]}))d\vartheta\hspace{1cm}(\text{by }\eqref{eq:derivative-lipschitz-full})\\
\le &\ G(\omega)\cdot \|z_1-z_0\|(\|z_1\|+\|z_0\|),\hspace{1cm}(\text{by }\|z_\vartheta\|\le \|z_1\|+\|z_0\|),
\end{align*}
where $z_\vartheta :=z_0+\vartheta(z_1-z_0)$, and
\begin{equation}
\label{eq:Cr-choice}
G(\omega):=
\exp
\left[
Q_{t_0}
\left(
\norm{Y_\omega},
\|\mathbf X(\omega)\|_{\gamma;[0,t_0]}
\right)
\right]
\end{equation}
for a deterministic polynomial $Q_{t_0}$. Equation~\eqref{eq:Cr-choice} gives
\[
\log^+G(\omega)
\le
1+
Q_{t_0}
\left(
\norm{Y_\omega},
\|\mathbf X(\omega)\|_{\gamma;[0,t_0]}
\right).\]
The right-hand side is integrable by the moment assumptions. Thus, $$\lim_{n\to \pm \infty}\frac{1}{|n|}\log^+G(\theta_{nt_0}\omega)=0,$$
that is, $G$ is tempered in the sense of Definition~\ref{def:tempered}. Now, similar to the proof of~\cite[Theorem~5.3]{GaoLiu2026}, taking
\[
\rho(\omega)\equiv1,\qquad
f(\omega):=G(\omega),\qquad
r=1,\qquad g(x):=e^x,
\]
we have $h(x):=x^rg(x)=xe^x\geq x$ for all $x\geq0$.
Hence, for any $z_0,z_1\in\E$ with
$\|z_0\|,\|z_1\|<1$, we obtain
\begin{equation}\label{condi:eq-GVR2023-assum2.5}
\|P_\omega(z_1)-P_\omega(z_0)\|
\leq
\|z_1-z_0\|f(\omega)
h(\|z_1\|+\|z_0\|).
\end{equation}
Thus, condition~(2.5) in~\cite{GhaniRiedel2023}
is satisfied. 

Finally, since $\Phi(t_0,\omega,\cdot)$ is of class $C^2$,
it follows from \cite[Remark~2.11]{GhaniRiedel2023}
that the resulting local stable manifold is of class $C^1$.
This completes the proof.
\end{proof}

Extending the above discrete time to arbitrary positive times, we have the following conclusion.

\begin{corollary}
\label{cor:continuous-stable-manifold}
Let $0<\nu<\nu_1<-\mu^-$.  For every
$z\in W_{\loc}^{s,\nu}(\omega)$, there is a finite random constant
$C_{\nu_1}(\omega,z)$ such that
\[
\norm{
\Phi(t,\omega,z)-Y_{\theta_t\omega}
}
\le
C_{\nu_1}(\omega,z)\exp(-\nu_1t),
\qquad
\forall t\in\mathbb R_{\ge 0}.\]
\end{corollary}

\begin{proof}
The proof is analogous to that of~\cite[Corollary~5.9]{GaoLiu2026} and is therefore omitted.
\end{proof}

Next, we turn to the local unstable manifold. Assume now that at least one Lyapunov exponent is positive and define the slowest unstable exponent
\[\mu^+:=\min\{\mu_i:\mu_i>0\}.\]

\begin{definition}
\label{def:local-unstable-set}
For $0<\nu<\mu^+$ and a positive random radius $r(\omega)$, define
\[
\cU_{\nu,r}(\omega)
:=
\Big\{
z\in\E:\ 
\sup_{n\ge0}
\exp(\nu nt_0)
\norm{
\Phi(-nt_0,\omega,z)-Y_{\theta_{-nt_0}\omega}
}
<
r(\omega)
\Big\}.\]
\end{definition}

For the positive Lyapunov exponents, we have the following local unstable manifold theorem.

\begin{theorem}[Local unstable manifold]\label{thm:local-unstable-manifold}
Assume the hypotheses of Proposition~\ref{thm:operator-met} and suppose that $\mu_1>0$. Let
$0<\nu<\mu^+$. Then there is a $\theta_{t_0}$-invariant subset
$\Omega_u\subseteq\Omega$ of full measure and an immersed $C^1$-submanifold 
$W_{\loc}^{u,\nu}(\omega)\subseteq\E$ with the following properties. We call submanifolds $W_{\loc}^{u,\nu}(\omega)$ the {\bf local unstable manifold} of $Y_\omega$ with rate $\nu$.
\begin{enumerate}
\item There are positive random variables 
$r_1^{u,\nu}(\omega)$ and $r_2^{u,\nu}(\omega)$ such that
\[\liminf_{n\to\infty}
\frac1n\log r_i^{u,\nu}(\theta_{-nt_0}\omega)
\geq0,\qquad i=1,2,\] and 
\begin{align*}
\cU_{\nu,r_1^{u,\nu}}(\omega)
\subseteq
W_{\loc}^{u,\nu}(\omega)
\subseteq
\cU_{\nu,r_2^{u,\nu}}(\omega).
\end{align*}

\item The tangent space $T_{Y_\omega}W_{\loc}^{u,\nu}(\omega)$ to the unstable manifold $W_{\loc}^{u,\nu}(\omega)$ at $Y_\omega$ is $U_\omega$.

\item For $0< \nu_1\le \nu_2<\mu^+$, \[W_{\loc}^{u,\nu_2}(\omega)\subseteq W_{\loc}^{u,\nu_1}(\omega),\] and for all sufficiently large $n$,
\[W_{\loc}^{u,\nu_1}(\omega)
\subseteq
\Phi
\left(
nt_0,\theta_{-nt_0}\omega,
W_{\loc}^{u,\nu_2}(\theta_{-nt_0}\omega)
\right).\]

\item For every $z\in W_{\loc}^{u,\nu}(\omega)$,
\[\limsup_{n\to\infty}
\frac1{nt_0}
\log
\norm{
\Phi(-nt_0,\omega,z)-Y_{\theta_{-nt_0}\omega}
}
\le
-\mu^+,\]
and
\[\limsup_{n\to \infty}\frac{1}{nt_0}\log\Big[ \sup \Big \{\frac{\|\Phi(-nt_{0},\omega,\bar{z})-\Phi(-nt_{0},\omega,z)\|}{\|\bar{z}-z\|}, \bar z\neq z, \text{ and } z,\,\bar z\in W_{\mathrm{loc}}^{u,\nu}(\omega)\Big \}\Big]\le -\mu^+.\]
\end{enumerate}
\end{theorem}

\begin{proof}
As in the proof of Theorem~\ref{thm:local-stable-manifold}, conditions~\eqref{condi:integ} and~\eqref{condi:eq-GVR2023-assum2.5} hold. 
Taking $\rho(\omega) := 1$ for all $\omega\in \Omega_{s}$, we see that condition~(2.22) in~\cite{GhaniRiedel2023} holds. Moreover, we take $f:=G$, which is tempered in both
time directions. Since the solution maps are $C^2$-diffeomorphisms,
backward orbits are unique.
Applying~\cite[Theorem~2.17 and Remark~2.18~(i)]{GhaniRiedel2023}
to the discrete-time cocycle generated by $\Phi(t_0,\omega,\cdot)$
with rate $t_0\nu$ and smallest positive Lyapunov exponent $t_0\mu^+$
yields the assertions and completes the proof.
\end{proof}

\begin{remark}~\label{rmk-unsta}
For $z\in W_{\loc}^{u,\nu}(\omega)$, if $t\in \mathbb R_{>0}$, then
\[\limsup_{t\to \infty}\frac{1}{t}\log\|\Phi(-t,\omega,z)-Y_{\theta_{-t}\omega}\|\le -\mu^+<\infty.\]
Moreover, if $0<\nu_1 <\nu$, then for $t$ large enough, one has $W_{\loc}^{u,\nu}(\omega)\subseteq \Phi(t,\theta_{-t}\omega,W_{\loc}^{u,\nu_1}(\theta_{-t}\omega))$.
\end{remark}

Finally, for the neutral directions, there is the following local center manifold theorem.

\begin{theorem}[Local center manifold]
\label{thm:local-center-manifold}
Assume the hypotheses of Proposition~\ref{thm:operator-met} hold. Suppose that
$C_\omega\ne\{0\}$ and $0<\nu<\min\left\{\mu^+,\,-\mu^-\right\}$. Let $\mathbb N t_0=\{nt_0: n\in \mathbb N_0\}$. Then there exist a $\theta_{t_0}$-invariant subset
$\Omega_c\subseteq \Omega$ of full measure, a continuous cocycle $\bar{\Phi}:\mathbb N t_0\times \Omega_c\times \E\to \E$, a positive variable $\rho_c: \Omega_c\to (0,\infty)$, and a family of immersed $C^1$-submanifolds $W_{\loc}^{c,\nu}(\omega)\subseteq\E$ such that the following properties hold for any $\omega\in\Omega_c$. We call submanifolds $W_{\loc}^{c,\nu}(\omega)$ the {\bf local center manifold} of $Y_\omega$ with rate $\nu$. 

\begin{enumerate}
	\item The random variable $\rho_c$ satisfies $$\liminf_{n\to \infty}\frac 1n \log \rho_{c}(\theta_{nt_{0}}\omega)\geq 0.$$ Moreover, for each $z\in \E$ with $\|z-Y_\omega\|\le \rho_c(\omega)$, we have
\[\bar{\Phi}(t_0,\omega,z)=\Phi(t_0,\omega,z).\]
	\item For any $\omega\in \Omega_c$, there exists a function $$h_{\omega}^{c}: C_{\omega}\to  W_{\mathrm{loc}}^{c,\nu}(\omega)\subseteq \E,\qquad v_{\omega}\mapsto h_\omega^c(v_\omega):=Y_\omega+\Pi_\omega^0(\Gamma),$$ 
	where $\Gamma$ is the unique fixed point that satisfies $I_\omega(v_\omega,\Gamma)=\Gamma$ and the map $$I_\omega:C_\omega\times ( \Sigma_\omega^\nu\cap B(0,R(\omega)))\to \Sigma_\omega^\nu$$ is defined in~\cite[Proposition~3.5]{center2025}, such that the following statements hold:
\begin{enumerate}
\item $h_{\omega}^{c}$ is a homeomorphism and is Lipschitz continuous.
    
\item $W_{\mathrm{loc}}^{c,\nu}(\omega)$ is $\bar{\Phi}$-invariant, i.e., for any $n\in \mathbb N_0$, we have
\[\bar{\Phi}(nt_{0}, \omega, W_{\mathrm{loc}}^{c,\nu}(\omega))\subseteq W_{\mathrm{loc}}^{c,\nu}(\theta_{nt_{0}}\omega).\] 
\item for any $z_{\omega}\in  W_{\mathrm{loc}}^{c,\nu}(\omega)$, there exists a sequence $\{z_{\theta_{-nt_{0}}\omega}\}_{n\in\mathbb N_0}$, such that, if for any negative integer $j$, we define $\bar{\Phi}(jt_{0},\omega,z_{\omega}):=z_{\theta_{jt_{0}}\omega}$, then for any integer $j$ and $k\in \mathbb N_0$,
    \[
    \bar{\Phi}(kt_{0},\theta_{jt_{0}}\omega, \bar{\Phi}(jt_{0},\omega,z_{\omega}))
    =\bar{\Phi}((k+j)t_{0},\omega,z_{\omega}),
    \]  
and 
    \[
    \sup_{j}\exp(-\nu t_0 |j|)\|\bar{\Phi}(jt_{0},\omega,z_{\omega})-Y_{\theta_{jt_{0}}\omega}\|<\infty.
    \]
\end{enumerate}
\end{enumerate}  
\end{theorem}

\begin{proof}
By the proof of Theorem~\ref{thm:local-stable-manifold},
conditions~\eqref{condi:integ} and
\eqref{condi:eq-GVR2023-assum2.5} hold.
Taking
\[
\rho(\omega)\equiv1,\qquad
f(\omega):=G(\theta_{-t_0}\omega),
\qquad h(x):=x,\quad x\geq0,
\]
we obtain
\[
\|P_\omega(z_1)-P_\omega(z_0)\|
\leq
\|z_1-z_0\|f(\theta_{t_0}\omega)
h(\|z_1\|+\|z_0\|)
\]
for all $z_0,z_1\in\E$ with $\|z_0\|,\|z_1\|<1$.
The temperedness of $f$ follows from that of $G$.

Applying \cite[Proposition~3.5 and Theorem~3.14]{center2025}
to the discrete-time cocycle generated by
$\Phi(t_0,\omega,\cdot)$ with rate $t_0\nu$,
and using the $C^2$-regularity of the solution maps,
we obtain the asserted $C^1$-center manifolds and
the modified cocycle $\bar{\Phi}$.
The local agreement of $\bar{\Phi}$ and $\Phi$
follows from the cutoff construction, and the last
assertion follows from \cite[Definition~3.11]{center2025}.
This completes the proof.
\end{proof}

\section{Matrix-valued non-commutative rough differential equations}\label{sec:examples} 
In this section, we illustrate the applicability of our main results to matrix-valued non-commutative rough differential equations. Let $M_N(\C)$ denote the space of $N\times N$ complex matrices, where $N\in\mathbb N$. The space of all Hermitian matrices is denoted by $$\E:=\{A\in M_N(\C):A^*=A\},$$
where $A^*$ is the conjugate transpose of the matrix $A$. 
Let $\A=M_N(\C)$ with normalized trace
\begin{align*}
\varphi_N(A)=\frac1N\operatorname{Tr}(A),\qquad \forall A\in\mathcal A
\end{align*}
and let $H_1,\ldots,H_d\in\E$ be fixed Hermitian matrices.
Let $\mathbf B=(B,\bbB)$ be a real
geometric $\gamma$-H\"older rough path in $\R^d$ on $[0,T]$, where $1/3<\gamma\le1/2$.

\begin{proposition}~\label{prop:matrix-product-lift}
If we define the path
\begin{align}~\label{eq:matrix-X}
X:[0,T]\to \E,\qquad t\mapsto 
\sum_{i=1}^d H_i B_t^i
\end{align}
and for any fixed $(s,t)\in \Delta_{[0,T]}$,
\begin{align*}
\bbX_{s,t}: \A\widehat\otimes\A \to \A,\qquad U\mapsto 
\sum_{i,j=1}^d\left(U\sharpact H_i\right)H_j\bbB_{s,t}^{i,j},
\end{align*}
then the pair $(X,\bbX)$ is a geometric product rough
path.  
\end{proposition}

\begin{proof}
For any $0\le s\le u \le t \le T$ and $U\in\A\widehat\otimes\A$, Chen's identity for $\bbB$ gives
\begin{align*}
(\delta\bbX)_{s,u,t}[U]
=&\ \mathbb X_{s,t}(U)-\mathbb X_{s,u}(U)-\mathbb X_{u,t}(U)\\
=&\ \sum_{i,j}\left(U\sharpact H_i\right)H_j (\mathbb B_{s,t}^{i,j}-\mathbb B_{s,u}^{i,j}-\mathbb B_{u,t}^{i,j})\\
=&\ \sum_{i,j}\left(U\sharpact H_i\right)H_j B_{s,u}^i B_{u,t}^j\\
=&\ 
\left[ U\sharpact \left(\sum_iH_i B_{s,u}^i \right) \right]\left(\sum_jH_j B_{u,t}^j \right)\hspace{1cm}(\text{by }B_{s,u}^i, B_{u,t}^j\in \mathbb R)\\
=&\ 
\left(U\sharpact X_{s,u}\right)X_{u,t}.
\end{align*}
This is the product Chen identity \eqref{eq:product-chen}.
Furthermore,
\begin{align*}
\norm{\bbX_{s,t}}_{\cL(\A\widehat\otimes\A,\A)}
\le &\ \left(\sum_{i,j}\norm{H_i}\norm{H_j} \sup_{s<t}\frac{\|\bbB_{s,t}^{i,j}\|}{|t-s|^{2\gamma}}\right)\abs{t-s}^{2\gamma}.
\end{align*}

Let $B^n$ be smooth rough path approximations of $\mathbf B$.  Then
$X_t^n=\sum_iH_i B_t^{n,i}$ is smooth, and direct expansion of its classical product area
gives
\begin{align*}
\bbx_{s,t}^n[U]
=
\sum_{i,j}
\left(
U\sharpact H_i
\right)
H_j
\bbB_{s,t}^{n,i,j}.
\end{align*}
Thus the smooth product lifts converge to $(X,\bbX)$, proving geometricity.
\end{proof}

Next, we show that the above construction transforms a rough path cocycle into a product rough path cocycle.

\begin{proposition}~\label{ex:prop-cocycle}
In the setting of Proposition~\ref{prop:matrix-product-lift}, let $(\Omega,\mathcal F,\mathbb P,\{\theta_t\}_{t\in\mathbb R})$ be an invertible measure-preserving dynamical system. If $$\mathbf B=(B,\mathbb B):\Omega\to \mathcal D^\gamma(\mathbb R,\mathbb R^d),\qquad \omega \mapsto \mathbf B(\omega)$$ is a rough path cocycle, then $$\mathbf X=(X,\bbX):\Omega\to \mathcal D^\gamma(\mathbb R, \E),\qquad \omega \mapsto \mathbf X(\omega)$$ is a product rough path cocycle.
\end{proposition}

\begin{proof}
According to Definition~\ref{def:product-rp-cocycle}, we need to prove~\eqref{eq:product-cocycle}. First of all, for every $\omega\in\Omega$ and all $s,t\in\R$ with $t\ge0$, 
\begin{align*}
X_{s,s+t}(\omega)= \sum_{i=1}^d H_i (B_{s+t}^i(\omega)-B_s^i(\omega)) 
=  \sum_{i=1}^d H_i B_{s,s+t}^i(\omega) 
=  \sum_{i=1}^d H_i B_{0,t}^i(\theta_s \omega) 
=  X_{0,t}(\theta_s \omega).
\end{align*}
Then, for every $U\in\A\widehat\otimes\A$,
\begin{align*}
\mathbb X_{s,s+t}[U](\omega)=  \sum_{i,j=1}^d(U\sharpact H_i)H_j \mathbb B_{s,s+t}^{i,j}(\omega) 
=  \sum_{i,j=1}^d(U\sharpact H_i)H_j \mathbb B_{0,t}^{i,j}(\theta_s \omega)
=  \mathbb X_{0,t}[U](\theta_s \omega).
\end{align*}
This completes the proof.
\end{proof}

Accordingly, we specialize~\eqref{NC-diff-eq} to the matrix-valued driving path $X$ defined in~\eqref{eq:matrix-X}. We refer to the resulting equation as the matrix-valued non-commutative rough differential equation. 

\begin{corollary}
\label{cor:matrix-manifolds}
Under the conditions of Proposition~\ref{ex:prop-cocycle}, if $\mathbf B$ is a rough path cocycle, 
then the corresponding matrix-valued non-commutative rough differential equation generates a random dynamical system on the Hermitian matrices space $\E$. Suppose further that this system admits a stationary point $Y$
and that 
$$\|Y_\omega\|\in \bigcap_{p\ge1}L^p(\Omega),\qquad \|\mathbf X(\omega)\|_{\gamma;[0,T]}\in \bigcap_{p\ge1}L^p(\Omega).$$ 
Then the local stable, unstable, and center manifold theorems
in Section~\ref{sec-manifolds} apply at $Y$ under their respective spectral hypotheses. 
\end{corollary}

\begin{proof}
Propositions~\ref{prop:matrix-product-lift} and~\ref{ex:prop-cocycle} verify the enhanced driver assumptions.
All other statements are direct applications of 
Proposition~\ref{thm:operator-met}, Theorems~\ref{thm:solution-cocycle},~\ref{thm:local-stable-manifold}, \ref{thm:local-unstable-manifold}, and
\ref{thm:local-center-manifold}.
\end{proof}

\vskip 0.1in

\noindent
{\bf Acknowledgments.} Xing Gao is supported by the National Natural Science Foundation of China (12571019), the Natural Science Foundation of Gansu Province (25JRRA644) and Innovative Fundamental Research Group Project of Gansu Province (23JRRA684).  
 
\noindent
{\bf Declaration of interests. } The authors have no conflicts of interest to disclose.

\noindent
{\bf Data availability. } Data sharing is not applicable as no new data were created or analyzed.

\end{document}